\documentclass[11pt,a4paper]{article}
\usepackage[T1]{fontenc}
\usepackage{times}
\usepackage{amsmath,amsthm,amsfonts,amssymb,graphicx}
\usepackage[authoryear,round]{natbib}
\usepackage[hidelinks]{hyperref}
\hypersetup{pdfauthor={Giuseppe Petrillo},pdftitle={When is a Hawkes process a Cox process?}}
\numberwithin{equation}{section}
\theoremstyle{plain}
\newtheorem{theorem}{Theorem}[section]
\newtheorem{lemma}[theorem]{Lemma}
\newtheorem{corollary}[theorem]{Corollary}
\newtheorem{proposition}[theorem]{Proposition}
\theoremstyle{definition}
\newtheorem{example}[theorem]{Example}

\newcommand{\E}{\mathbb E}
\newcommand{\PP}{\mathbb P}
\newcommand{\R}{\mathbb R}
\newcommand{\Nzero}{\mathbb N_0}
\newcommand{\dd}{\,\mathrm d}
\newcommand{\e}{\mathrm e}
\newcommand{\ind}{\mathbf{1}}

\newcommand{\Mell}{\mathcal M}
\newcommand{\var}{\operatorname{Var}}
\newcommand{\cov}{\operatorname{Cov}}
\newcommand{\diag}{\operatorname{diag}}
\newcommand{\essinf}{\operatorname{ess\,inf}}

\begin{document}
\thispagestyle{plain}
\begin{center}
{\LARGE\bfseries When is a Hawkes process a Cox process?\par}
\vspace{10pt}
{\scshape By Giuseppe Petrillo}\par
\smallskip
\textit{Laboratoire de Physique, ENS de Lyon, CNRS, Lyon, France}\par
\href{mailto:giuseppe.petrillo@ens-lyon.fr}{giuseppe.petrillo@ens-lyon.fr}
\end{center}
\begin{center}\small\scshape Abstract\end{center}
\noindent
Hawkes gave an example of a self-exciting process with the same second-order properties as a doubly stochastic Poisson process. We ask when the two descriptions give the same law. For a stationary linear Hawkes process with a positive background rate and a continuous nonnegative subcritical kernel, this happens precisely for an exponential response or a zero kernel. The distinction can be tested from event times alone. We construct a sequence of tests of the Cox hypothesis with finite-sample size control and pointwise consistency against mixing alternatives outside the Cox class. The count configurations used for testing matter. For the modified Omori response the process is not Cox, yet the two times in a window containing exactly two arrivals are, in random order, a mixture of independent identically distributed draws. This restriction can fail when magnitudes are recorded. We examine the power of low-order tests and apply them to the Southern California earthquake catalogue.

\medskip\noindent{\small\textit{Some key words:} Cox process\kern.5em$\cdot$\kern.5em Hawkes process\kern.5em$\cdot$\kern.5em Identifiability\kern.5em$\cdot$\kern.5em Mixed Poisson law\kern.5em$\cdot$\kern.5em Point process.}

\section{Introduction}\label{sec:intro}

An earthquake is followed by an increase in the rate of seismic activity. One possible explanation is that the earthquake has triggered others. Another is that the rate was already high and the earthquake has provided information about its value. Even with a complete record of the occurrence times, can one distinguish the two explanations?

In a paper published in \textit{Biometrika}, \citet{Hawkes} exhibited a self-exciting process and a doubly stochastic Poisson process with the same mean rate and covariance density. His example has an exponential response. We consider the stationary linear Hawkes process with predictable intensity
\begin{equation}\label{eq:hawkes}
 \lambda_t=\mu+\int_{(-\infty,t)} g(t-s)\,N(\dd s).
\end{equation}
We ask whether there exists a locally finite random measure $\Xi$ such that, conditionally on $\Xi$, the points form a Poisson process of mean measure $\Xi$. Equivalently, for every measurable $0\le h\le1$ equal to one outside a bounded set,
\begin{equation}\label{eq:cox}
 \E\prod_{t_i\in N}h(t_i)
   =\E\exp\left\{-\int_{\R}(1-h(t))\,\Xi(\dd t)\right\}.
\end{equation}
No regularity or parametric form is imposed on $\Xi$. Checking \eqref{eq:cox} for step functions suffices. It determines all joint count distributions and, when it exists, the law of the directing measure \citep[Theorem 13.7]{Last}.

\begin{theorem}\label{th:main}
Let $N$ be the stationary linear Hawkes process of finite mean intensity given by \eqref{eq:hawkes}, with $\mu>0$, $g\colon[0,\infty)\to[0,\infty)$ continuous and $\int_0^\infty g(t)\dd t<1$. Then $N$ is a Cox process if and only if either $g\equiv0$ or
\begin{equation}\label{eq:exp}
                g(t)=k\e^{-\beta t},\qquad 0<k<\beta .
\end{equation}
\end{theorem}

For example, consider the two responses
\[
  k\e^{-pt/c}\qquad\text{and}\qquad k(1+t/c)^{-p},\qquad c>0,\quad p>1.
\]
They have the same initial value and slope. Take $k$ small enough for both processes to be stationary. In the first case no observation of the event times, however long, can distinguish the Hawkes law from a suitably chosen Cox law. The second process has no such representation. The distinction concerns the response to a single event. A mean rate measured after an event generally includes contributions from several generations of descendants.

The question of contagion versus heterogeneity predates the Hawkes model. \citet{Feller} discussed it in connection with accident statistics. A simple example is obtained by drawing a constant Poisson rate from a Gamma distribution with shape $a$ and rate $b$. Given the observations up to time $t$ the predicted rate is $(a+N(0,t])/(b+t)$, which increases at each arrival \citep{KS}. Here all past events have the same weight. In \eqref{eq:hawkes} the contribution of an event depends on its age.

The Poisson cluster representation of \citet{HO} does not by itself answer the question. Given the immigrants, each individual produces a Poisson process of children, and each child in turn produces a new family. In a Cox representation one must obtain conditional independence of counts on disjoint sets for the entire observed process. \citet{Mecke} characterised Cox processes by the existence of an inverse independent thinning for every retention probability. Our problem is to express the restriction directly in terms of $g$.

There is a related issue in the use of second-order statistics. Within the class of causal linear Hawkes processes the first two orders identify the kernel under the hypotheses of \citet{BM}. When an unobserved environment is allowed, optimal linear prediction can give a Hawkes approximation with the correct second-order properties \citep{Sinzger}. \citet{Jung} study the analogous ambiguity for multivariate models with common signals and use third-order cumulants for identification in parametric families. In \eqref{eq:cox} the choice of the mixing law is unrestricted. In particular, even complete knowledge of the law of an exponential Hawkes process leaves the two representations available.

We first construct the directing measure for \eqref{eq:exp}. The calculation gives a simple interpretation of the jump $k$ in \eqref{eq:hawkes}. It equals the change in the conditional mean of a latent rate whose evolution is autonomous. To prove the converse we condition on a long empty interval and examine the probabilities of specified configurations with no other points in a fixed window. Coalescing groups of points yield Gamma marginal moments. The order of the groups determines their mixed moments. In Sections~\ref{sec:moments} and \ref{sec:kernel} we show that positivity of a joint law with these moments requires
\[
                 g(0)g(s+u)=g(s)g(u),\qquad s,u>0.
\]
No derivative of $g$ enters this argument.

There is a statistical difficulty even when the answer is unique. We prove that the Cox hypothesis can be tested consistently from times alone, then exhibit a non-Cox process for which every conditional pair of times in a window has the mixture form required under the null. The example is the modified Omori response used in statistical seismology. Recording the magnitudes breaks this particular equivalence. We use both results to examine the interpretation of a test on the Southern California catalogue.

\section{The directing measure for exponential response}\label{sec:construction}

Assume \eqref{eq:exp}. Let $X$ be a continuous-state branching process with immigration (CBI), with branching mechanism $\Psi$ and immigration mechanism $\Phi$. Our convention for the signs is fixed by
\begin{align}
 \E_y\exp\left(-zX_t-q\int_0^t X_s\dd s\right)
 &=\exp\left(-y v_t-\int_0^t\Phi(v_s)\dd s\right),\label{eq:cbi}\\
 \dot v_t&=q-\Psi(v_t),\qquad v_0=z,\quad q,z\ge0.\notag
\end{align}
A function $f$ is completely monotone if it is smooth on $(0,\infty)$ and $(-1)^jf^{(j)}\ge0$ for every $j\ge0$. A Bernstein function is a nonnegative function with completely monotone derivative. If $\Phi$ is a Bernstein function vanishing at zero and $\Psi(0)=0$ with $\Psi'$ a Bernstein function, these are admissible mechanisms. Indeed, integrating the L\'evy representation of $\Psi'$ gives
\[
  \Psi(z)=b z+\tfrac12 \sigma^2 z^2+
   \int_{(0,\infty)}(\e^{-zx}-1+zx)\,\frac{\nu(\dd x)}{x},
   \qquad \int(1\wedge x)\nu(\dd x)<\infty .
\]
Here $b=\Psi'(0+)\ge0$. If $b>0$ and $\Phi'(0+)<\infty$, the invariant distribution has Laplace transform
\begin{equation}\label{eq:invariant}
       \exp\left(-\int_0^z \frac{\Phi(v)}{\Psi(v)}\dd v\right).
\end{equation}
For these facts see \citep{SSV} and \citep[Theorems 8.8 and 10.4]{Li}. We use \eqref{eq:cbi} successively on intervals where $q$ is constant.

\begin{proposition}\label{prop:filter}
For the kernel \eqref{eq:exp} a directing measure is $X_t\dd t$, where $X$ is stationary with
\begin{equation}\label{eq:cbiexpl}
 \Psi(z)=\frac{\beta}{k}(1+kz)\log(1+kz)-kz,\qquad
 \Phi(z)=\frac{\beta\mu}{k}\log(1+kz).
\end{equation}
In this representation, given the past of $N$ strictly before a deterministic time $t$, the law of $X_t$ is Gamma with shape $\lambda_t/k$ and scale $k$.
\end{proposition}

The calculation behind the representation is as follows. If $X$ initially has a gamma law of mean $m$ and scale $k$, absence of points up to $t$ leaves the scale unchanged and changes the mean to $\mu+(m-\mu)\e^{-\beta t}$. Observing a point size-biases that distribution, increasing the shape by one. The predicted rate therefore increases by exactly $k$. The latent process evolves without feedback from the observed points. The filtering calculation, including the stationary initialisation, is given in Supplementary Material, \S S1.

\section{Small intervals and mixed moments}\label{sec:moments}

We turn to the converse. We formulate the first steps for an independently marked model, since the argument also applies when the marks are subsequently discarded. At each event a variable $Y$ of law $F$ is drawn independently of the past. Given the full history the intensity is
\begin{equation}\label{eq:marked}
 \lambda_t=\mu+\sum_{t_i<t}Y_i g(t-t_i),\qquad
 \essinf Y=1,\quad \E Y<\infty,\quad
 n=\E Y\int_0^\infty g(v)\dd v<1 .
\end{equation}
Any strictly positive essential infimum can be absorbed in $g$. In \eqref{eq:marked} $N$ counts all events, irrespective of their marks. For random $Y$ the intensity with respect to the times alone is a conditional projection. Replacing the marks by their mean generally gives a different law.

\subsection{Removing the past}

We use the stationary Poisson family construction \citep{HO,BMass}. An immigrant of mark $Y$ produces children at relative times given by a Poisson process of intensity $Yg(v)\dd v$. Each child draws a fresh mark and reproduces independently. The whole family $C$, including its root, has $\E|C|=1/(1-n)$. Adding the predictable intensities of all the offspring processes and the immigrants gives \eqref{eq:marked}. We work with this stationary construction. In particular no finite mean age of reproduction is required.

\begin{lemma}\label{lem:void}
If the stationary process of all times in \eqref{eq:marked} is Cox, then, for the process started with empty history at $0$, counts on any finite partition of $[0,T]$ are a mixture of independent Poisson variables.
\end{lemma}

\begin{proof}
Condition on $N[-L,0)=0$. Under a Cox representation the law of the directing measure is reweighted by $\exp[-\Xi([-L,0))]$ and normalised. The future still has conditionally independent Poisson counts. In the family construction, regard each immigrant together with its entire family as a point of a marked Poisson process. The conditioning removes the families meeting $[-L,0)$ and leaves all others unchanged. Immigrants after zero give the empty-history process. The expected number of points in $[0,T]$ from the remaining older families is bounded by
\[
 \mu\int_L^\infty\E C([u,u+T])\dd u
       \le\mu T\,\E C([L,\infty))\longrightarrow0 .
\]
This coupling gives convergence in total variation on the window. For a mixed Poisson variable $K$ with mixing variable $U$,
\[
 \PP(U>2m)\,\PP\{\operatorname{Pois}(2m)>m\}\le\PP(K>m).
\]
Thus tightness of total counts implies tightness of total masses. On a given partition take a subsequential limit of the vectors of masses and pass to the limit in the joint generating function.
\end{proof}

\subsection{Densities of isolated configurations}

In the empty-history process we allow a continuous deterministic background $b(t)>0$ on $I=[0,T]$. For ordered times $0<v_1<\cdots<v_m<T$, denote by $j_m(v)$ the density on the ordered simplex of these points and no others in $I$. Write $j_0=\PP\{N(I)=0\}$. With
\[
 q(t)=\int_0^{T-t}g(v)\dd v,\qquad L_Y(u)=\E\e^{-uY},
\]
the product of the successive hazards and survival probabilities gives
\begin{equation}\label{eq:jan}
 \frac{j_m(v)}{j_0}
 =\E_F\left[
 \prod_{\ell=1}^m\left(b(v_\ell)+
     \sum_{j<\ell}g(v_\ell-v_j)Y_j\right)
 \exp\left\{-\sum_{\ell=1}^m q(v_\ell)Y_\ell\right\}\right].
\end{equation}
The expectation is over independent marks. The factor due to $b$ in the survival probability cancels against $j_0$. These are ordered Janossy densities \citep{DVJ,Last}. At interior points with $q(v_\ell)>0$, exponential damping gives continuity up to coincidences within the ordered simplex, even for marks with infinite variance.

\begin{lemma}\label{lem:local}
Suppose that the mixed Poisson property of Lemma~\ref{lem:void} holds on $I$. Fix $0<t_1<\cdots<t_d<T$ with $q(t_i)>0$. For any $k>0$ there is a nonnegative random vector $X$ such that, for every $m\in\Nzero^d$,
\begin{equation}\label{eq:local}
           \E X^m=k^{-|m|}j_{|m|}(t^{[m]})/j_0 .
\end{equation}
Here $X^m=\prod_i X_i^{m_i}$, $|m|=\sum_i m_i$, and $t^{[m]}$ repeats $t_i$ precisely $m_i$ times in order. Values at coincidences mean continuous limits.
\end{lemma}

\begin{proof}
For each small $\epsilon>0$ use disjoint intervals $B_i$ of length $\epsilon$ about $t_i$ and their complement in $I$. Write $U_i$ for the mixing masses on the intervals and $U$ for the total mass. Tilt their joint law by $\e^{-U}/j_0$. Under this law the moment of $\prod_i U_i^{m_i}$ is the probability of the specified counts and no other points, multiplied by $\prod_i m_i!$ and divided by $j_0$. Integration of \eqref{eq:jan} on each ordered group contributes a volume $\epsilon^{m_i}/m_i!$. Thus all mixed moments of $(U_i/(k\epsilon))_i$ converge to \eqref{eq:local}. The first moments give tightness. Moments of twice each order give uniform integrability along any weakly convergent subsequence. This constructs a single vector for all multi-indices without assuming a density for a directing measure.
\end{proof}

If $g(0)=0$ and $g(s)>0$, choose $t_2=t_1+s$ and $T$ large enough that both $q(t_i)>0$. Set $k=1$ and divide each $X_i$ by $L_Y(q(t_i))$. By \eqref{eq:jan} the resulting variables have means $b(t_i)$ and second moments $b(t_i)^2$. They are constant, yet their covariance computed from \eqref{eq:local} is
\[
 b(t_1)g(s)\frac{\E[Y\e^{-q(t_1)Y}]}{L_Y(q(t_1))}>0 .
\]
Consequently $g(0)=0$ forces $g\equiv0$ on the half-line under the stationary Cox hypothesis.

For $k=g(0)>0$ put $r=g/k$, $a_i=b(t_i)/k$ and
\[
 R_{ij}=\begin{cases}r(t_i-t_j),&j\le i,\\0,&j>i.\end{cases}
\]
If $Y=1$, take $Z_i=\e^{q(t_i)}X_i$. Each successive repetition of time $t_i$ adds one to the normalised intensity. We obtain
\begin{equation}\label{eq:moments}
 \E Z^m=\prod_{i=1}^d
     \left(a_i+\sum_{j<i}R_{ij}m_j\right)_{m_i},
 \qquad (x)_m=\frac{\Gamma(x+m)}{\Gamma(x)} .
\end{equation}
The marginal distributions are Gamma with shape $a_i$ and unit scale, since each marginal moment sequence is determinate. The existence of a joint distribution in \eqref{eq:moments} imposes further restrictions.

\subsection{A triangular moment problem}

For the next result $R$ can be any nonnegative lower triangular matrix with unit diagonal. Vector inequalities are understood componentwise. Write $I_d$ for the identity matrix and $\psi_1=(\log\Gamma)''$ for the trigamma function.

\begin{lemma}\label{lem:mellin}
Let $a>0$ and suppose a nonnegative random vector $Z$ satisfies \eqref{eq:moments}. Set $P=I_d-R^{-1}$ and $c=R^{-1}a$. For real $z$ with $y=a+Rz>0$ one has $c+Py>0$ and
\begin{equation}\label{eq:mellin}
 \Mell(z)=\E Z^z=\prod_{i=1}^d\frac{\Gamma(y_i)}{\Gamma(c_i+(Py)_i)} .
\end{equation}
In particular $P\ge0$, $c\ge0$ and for every $y>0$,
\begin{equation}\label{eq:hessian}
 \diag(\psi_1(y_i))-P^\top\diag\big(\psi_1(c_i+(Py)_i)\big)P
 \quad\text{is positive semidefinite}.
\end{equation}
The sum of each column of $P$ is at most one.
\end{lemma}

\begin{proof}
The main point is the passage from integer to real exponents. Write $Z'=(Z_1,\ldots,Z_{d-1})$. For $m'\in\Nzero^{d-1}$, tilt the law by $(Z')^{m'}/\E(Z')^{m'}$. By \eqref{eq:moments}, $Z_d$ under this tilt is Gamma with shape $a_d+v$, where $v=\sum_{j<d}R_{dj}m_j$. Comparing its density with the original Gamma density gives
\[
 \E[(Z')^{m'}\mid Z_d=x]
   =\E (Z')^{m'}\,x^v\frac{\Gamma(a_d)}{\Gamma(a_d+v)} .
\]
It follows that the vector $H=(Z_j/Z_d^{R_{dj}})_{j<d}$ is independent of $Z_d$. Indeed, given $Z_d\in A$ for any set of positive probability, the moments of $H$ equal
\[
       \E (Z')^{m'}\,\frac{\Gamma(a_d)}{\Gamma(a_d+v)} .
\]
The ratio is bounded uniformly in $v\ge0$. The Gamma marginal laws and H\"older's inequality imply $\E\exp(\eta\sum_{j<d}Z_j)<\infty$ for small $\eta>0$. Expanding in nonnegative powers gives the same finiteness for $H$ under each conditioning. These moments thus determine the conditional law, which is independent of $A$.

We now use induction on $d$, the case $d=1$ being the Gamma integral. For $z'=(z_1,\ldots,z_{d-1})$, let $w=\sum_{j<d}R_{dj}z_j$. By induction the left-hand side below is finite, and by independence
\[
             \E (Z')^{z'}=\E H^{z'}\,\E Z_d^w.
\]
Both factors are strictly positive. In particular $a_d+w>0$. Since $a_d+w+z_d=y_d>0$ as well, we get
\[
 \E Z^z=\E (Z')^{z'}\frac{\Gamma(a_d+w+z_d)}{\Gamma(a_d+w)} .
\]
This proves \eqref{eq:mellin} and positivity of all denominator arguments, as $a+(R-I_d)z=c+Py$.

Letting $y$ tend to zero gives $c\ge0$. Increasing one coordinate of $y$ at a time gives $P\ge0$. The logarithm of \eqref{eq:mellin} is convex in $y$, since it is the log moment generating function of $\log Z$ composed with an affine map. Its Hessian is \eqref{eq:hessian}. Fix all coordinates except $y_j$, multiply the $j$th diagonal inequality by $y_j$ and let $y_j$ tend to infinity. Since $x\psi_1(x)\to1$, the terms on the right tend to $P_{ij}$ for $P_{ij}>0$ and vanish otherwise. This proves the assertion about the column sums.
\end{proof}

\section{The form of the kernel}\label{sec:kernel}

The three-point restriction $P_{31}\ge0$ already implies $r(s+u)\ge r(s)r(u)$. This inequality is strict for the modified Omori law, which therefore passes this particular test. To obtain the reverse restriction we insert points between the second and third times, leaving the first gap unchanged.

\begin{lemma}\label{lem:grid}
Let $s,u>0$, $t_2=t_1+s$ and $t_i=t_2+(i-2)u/m$, $2\le i\le d=m+2$. Suppose \eqref{eq:moments} is realizable for every $m\ge1$ with $a_1>0$ fixed, $a_i=a(t_i)$ for $i\ge2$ and
\[
 R_{i1}=v(t_i-t_1)\quad(i>1),\qquad
 R_{ij}=r(t_i-t_j)\quad(2\le j\le i).
\]
Here $a$ is continuous and positive on $[t_2,t_2+u]$, $r$ is continuous and positive on $[0,u]$ with $r(0)=1$, and $v$ is nonnegative. Then
\begin{equation}\label{eq:gridconclusion}
                    v(s+u)=v(s)r(u).
\end{equation}
\end{lemma}

\begin{proof}
With $P,c$ as in Lemma~\ref{lem:mellin}, set
\[
 D=R^{-1}(0,a_2,\ldots,a_d)^\top.
\]
We have $D_1=0$, $D_2=a_2$ and $D_i=c_i+a_1P_{i1}\ge0$ for $i\ge2$. In \eqref{eq:hessian} choose $y_1=a_1$ and $y_i=(1-\theta)a_i$ for $i\ge2$, where $0<\theta<1$. The first diagonal entry gives
\begin{equation}\label{eq:curv}
 \psi_1(a_1)\ge\sum_{i=2}^d P_{i1}^2\psi_1((1-\theta)a_i+\theta D_i).
\end{equation}
Since $RP=R-I_d$ and $P_{21}=v(s)$, the last entry of the first column gives
\[
 \Delta:=v(s+u)-v(s)r(u)=\sum_{i=3}^d r(t_d-t_i)P_{i1}.
\]
Separate the term $i=2$ in \eqref{eq:curv}. Apply Cauchy--Schwarz to this last sum with weights $(1-\theta)a_i+\theta D_i$ and use $\psi_1(x)\ge x^{-2}$. Letting $\theta\uparrow1$ at fixed $m$ gives
\begin{equation}\label{eq:gridbound}
 \Delta^2\le\big[\psi_1(a_1)-v(s)^2\psi_1(a_2)\big]
                 \sum_{i=3}^d r(t_d-t_i)^2D_i^2 .
\end{equation}
This limit is valid also when some $D_i$ vanish.

Let $A=\max a$, $r_*=\min_{[0,u]} r$ and $h=u/m$. The last row of $RD$ shows that $\sum_{j=2}^dD_j\le A/r_*$. Subtracting consecutive rows, for $i\ge3$ we find
\[
 D_i=a_i-a_{i-1}
    +\sum_{j=2}^{i-1}\big[r(t_{i-1}-t_j)-r(t_i-t_j)\big]D_j .
\]
Thus $0\le D_i\le\omega_a(h)+\omega_r(h)A/r_*$, where $\omega_a,\omega_r$ are moduli of continuity on the indicated compact intervals. It follows that
\[
 \sum_{i=3}^d D_i^2\le \max_{i\ge3}D_i \sum_{i=2}^dD_i\longrightarrow0 .
\]
The left-hand side of \eqref{eq:gridbound} is independent of $m$, proving \eqref{eq:gridconclusion}.
\end{proof}

\begin{proof}[Proof of Theorem~\ref{th:main}]
Proposition~\ref{prop:filter} and the Poisson case give sufficiency. Necessity for $g(0)=0$ was proved after Lemma~\ref{lem:local}. Otherwise let $\ell$ be the first positive zero of $r=g/g(0)$, with $\ell=\infty$ if there is none. For $s+u<\ell$, take a window containing the grid of Lemma~\ref{lem:grid} in its interior. Lemmas~\ref{lem:void} and \ref{lem:local} give \eqref{eq:moments} with $v=r$ and $a=\mu/g(0)$. Hence $\log r$ is continuous and additive on $[0,\ell)$ whenever the sum belongs to this interval. Subdivision into equal parts and continuity give $\log r(t)=-\beta t$ there. A finite first zero contradicts continuity. Integrability gives $\beta>0$ and subcriticality gives $g(0)<\beta$.
\end{proof}

\subsection{Two consequences}

For an empty-history process with continuous positive background on a fixed window, the same proof gives the multiplicative identity at all positive lags whose sum is less than the window length and the first zero. The column bound for two times gives $r(s)\le1$, so $\beta\ge0$. The endpoint $\beta=0$ can occur on a finite window. For example, with $g=k$ and $b=\mu$ constant, take $\Xi(\dd t)=W\e^{kt}\dd t$, where $W$ has law $G_\mu$. The posterior law of $W$ given the observations up to $t$ is Gamma with shape $\mu/k+N(0,t]$ and rate $\e^{kt}/k$. The predicted rate immediately after $t$ is therefore $\mu+kN(0,t]$.

A mixture $r(t)=\int\e^{-bt}\,Q(\dd b)$ of decays with a nondegenerate probability law $Q$ violates the identity, since
\[
         r(2s)-r(s)^2=\var_Q(\e^{-bs})>0 .
\]
Here each arrival excites all the decay modes. Superposing independent exponential Hawkes processes has a different effect. Their independent directing measures add, so the superposition is Cox.

The Cox property is invariant under independent thinning with any fixed retention probability $p\in(0,1]$. One direction follows by multiplying the directing measure by $p$. Conversely, if the thinned process is directed by $\Xi$, a Cox process directed by $\Xi/p$ has the required thinned law. Thinning is injective on point process laws since it determines each joint count generating function on $(1-p,1)^d$. Thus the original process is Cox. This argument does not apply when the probability of retaining a point depends on its future productivity.

\begin{theorem}\label{th:blind}
Under \eqref{eq:marked}, with $\mu>0$ and $g$ continuous and nonnegative, a Cox representation of the stationary process of times requires either $g\equiv0$ or $g(t)=k\e^{-\beta t}$ with $\beta>k\E Y$. For an empty-history process on $[0,T]$ with continuous positive background and $g(0)>0$, a Cox representation requires $g(0)g(s+u)=g(s)g(u)$ for $s,u>0$ with $s+u<T$.
\end{theorem}

For example, the theorem applies if $\PP(Y>y)=y^{-\gamma}$, $y\ge1$, with $1<\gamma\le2$. Covariance-based arguments can fail for this distribution. The proof uses the exponential factors in \eqref{eq:jan} twice. The first use ensures existence of all the local moments. The second isolates the lower endpoint of the mark distribution.

For the proof we add one later time to the grid. Exponentially tilting its hypothetical mixing mass induces separate exponential tilts of the earlier productivities. Their lower endpoint is one. As the tilt increases, the mixed moments converge to \eqref{eq:moments}, so Lemma~\ref{lem:grid} applies. Supplementary Material, \S S2, justifies passage to this limit without assuming any higher moment of $Y$. Sections S3 and S4 give the finite-type classification and the additional condition for sufficiency under random productivity, respectively.

\section{Testing the Cox hypothesis from occurrence times}\label{sec:test}

\subsection{Which count probabilities can a Cox process have?}

The small intervals in the proof of Theorem~\ref{th:main} separate two laws, but the configurations involved may be very rare. We first give a criterion that applies to bins of any width. Let $K=(K_1,\ldots,K_d)$ count points in a partition of a block of length $T$. For $m\in\Nzero^d$ put
\[
 s_m=m!\,\PP(K=m),\qquad m!=\prod_i m_i!,\qquad
 H_{\ell,h}=(s_{u+v+h})_{|u|,|v|\le\ell},
\]
where $h$ is zero or one of the coordinate vectors $e_i$. These are probabilities of exact counts, multiplied by factorials. In particular no moment assumption on $K$ is needed.

\begin{lemma}\label{lem:stiel}
The law of $K$ is a mixture of products of Poisson laws if and only if $H_{\ell,h}$ is positive semidefinite for every $\ell$ and $h$.
\end{lemma}
\begin{proof}
Define the linear functional $L(x^m)=s_m$. Under the mixture, with random mean vector $U$, $L(P)=\E\{\exp(-\sum U_i)P(U)\}$. The matrix inequalities express $L(x^hQ^2)\ge0$ for every polynomial $Q$. Conversely, $s_{re_i}\le r!$ gives $\sum_{r\ge1}s_{re_i}^{-1/(2r)}=\infty$ in each coordinate, with the reciprocal of zero interpreted as infinite. By the multidimensional Stieltjes theorem of \citet[Theorem 1]{Schm}, $L$ has a representing measure $\nu$ on the positive orthant including its boundary. Monotone convergence gives
\[
  \int\exp\left(\sum_i x_i\right)\nu(\dd x)
       =\sum_m s_m/m!=1.
\]
Thus $\exp(\sum_i x_i)\nu(\dd x)$ is the required mixing probability.
\end{proof}

The one-dimensional version is also used in the analysis of photon counts \citep{Simon}. Here it is necessary to examine several bins jointly. A separate mixing law for each single count does not specify their dependence. The direction of testing also matters. \citet{Cadre} use replicated processes to test the Poisson hypothesis within the Cox class. Our null includes the entire Cox class and we observe one record.

\subsection{A test on a single record}

Fix a nonzero polynomial $Q$ and write $x^hQ(x)^2=\sum_m c_mx^m$. Define a score for a block, with zero coefficients outside this finite sum, by
\begin{equation}\label{eq:bet}
 S(m)=\frac{m!\,c_m}{\max_u u!\,|c_u|},\qquad
 E_L=\prod_{j=1}^{\lfloor L/T\rfloor}\{1-\rho S(K_j)\},\qquad 0<\rho<1 ,
\end{equation}
where $K_j$ are the successive block vectors on $[0,L)$. Under the Cox hypothesis, conditionally on the entire directing measure, the expected score in each block is nonnegative. Counts on disjoint blocks are independent under this conditioning. Consequently $\E E_L\le1$, even for a nonstationary directing measure. In the terminology of \citet{VW}, $E_L$ is an e-value. One can choose the polynomial, the shift $h$ and $\rho$ from preceding blocks. Conditional expectation given the directing measure and the preceding observations proves the same bound.

\begin{theorem}\label{th:test}
There is a sequence of tests based on times alone with size at most $\gamma$ at every observation length $L$ under every Cox law, and with power tending to one under every stationary non-Cox law of the unmarked process ergodic under shifts by each positive integer. In particular this holds whenever the stationary Hawkes process of times considered here is not Cox.
\end{theorem}

\begin{proof}
Use positive integer block lengths, equal dyadic subdivisions, rational polynomials $Q$, all the indicated shifts $h$ and rational $0<\rho<1$. Enumerate the resulting choices, with positive weights summing to one. At length $L$ take the weighted sum of the first $\lfloor L\rfloor$ products in \eqref{eq:bet}, assigning unused weight to one. Reject when the sum reaches $1/\gamma$ at this fixed horizon. The size assertion follows by Markov's inequality.

Suppose all these count vectors have Poisson mixtures. By stationarity the same is true after translating each block. For $j=2^m\to\infty$ use bins of width $2^{-j}$ on $[-j,j)$ and distribute the mixing masses uniformly inside their bins, with zero mass outside. The resulting random measures are tight for the vague topology. Indeed the mass on any fixed integer interval mixes its observed count for all large $j$, so the tail bound in Lemma~\ref{lem:void} applies on a compact exhaustion. Take a subsequential limit in distribution. The corresponding Cox processes converge by their Laplace functionals. On the other hand each can be coupled to the observed process by independently relocating its points uniformly inside the bins, omitting points outside $[-j,j)$. The change in the integral of a continuous compactly supported function tends to zero almost surely by uniform continuity and local finiteness. The limiting random measure therefore directs the given law.

For a non-Cox law some finite matrix must consequently have a negative quadratic form. The inequality is strict, so a rational vector suffices and $\E S(K)<0$. Since $|S|\le1$, the derivative at zero of $\E\log\{1-\rho S(K)\}$ is positive. For some rational $\rho$ the mean log factor is positive. The ergodic theorem gives exponential growth of this term, which eventually occurs with a fixed positive weight. A stationary subcritical Hawkes process is mixing under translations. It is a translation-equivariant function of a Poisson process of immigrants marked with their finite families. Independence on separated immigrant intervals and approximation by bounded intervals give mixing of the latter process. The same argument applies after discarding marks or retaining points by a fixed mark rule.
\end{proof}

This is a pointwise result. A finite list of matrices can miss the departure from the null, even in a long record. In \S\ref{sec:numeric} we fit the coefficients using the first half of a record and evaluate the product on the other half. The training sample need not be independent of the test sample under the marginal law.

\subsection{How close can a non-Cox law be to a Cox law?}

For stationary Hawkes processes with the same $\mu$ and branching ratio $0<n<1$, let $P_f^L$ denote the observation law on $[0,L)$ for kernel $nf$, with $f$ a probability density. Write $D$ for relative entropy. Entropy bounds for finite-memory Hawkes processes have been used in estimation by \citet[Lemma 4]{RS}. The following comparison keeps the stationary prehistory and allows arbitrarily long delays.

\begin{proposition}\label{prop:KL}
For any two delay densities $f_1,f_0$,
\begin{equation}\label{eq:kl}
 D(P_{f_1}^L\Vert P_{f_0}^L)
 \le \mu L\{(1-n)^{-3}-(1-n)^{-1}\}\,D(f_1\Vert f_0).
\end{equation}
\end{proposition}

\begin{proof}
Keep the whole immigrant family whenever it intersects the observation interval. Include its root time, its tree with children labelled independently of their delays, and all its edge delays. This is a finite Poisson process of families. For fixed tree size $m$ and delays, the admissible root times form a union of $m$ intervals of length $L$, of total length at most $mL$. In particular the mean number retained is at most $\mu L\E m$.

Conditional on the tree, let $a$ and $b$ be the two product densities of the $m-1$ delays. By the Poisson likelihood, the relative entropy of the retained family processes integrates $a\log(a/b)-a+b$ over admissible root times and delays, then averages over the common tree law with factor $\mu$. The integrand is nonnegative. Replacing the union length by $mL$ gives the bound $\mu L\E\{m(m-1)\}D(f_1\Vert f_0)$. For Poisson reproduction the recursion $m=1+\sum_{j=1}^{\mathrm{Pois}(n)}m_j$ with independent copies $m_j$ gives $\E m=(1-n)^{-1}$ and $\E m^2=(1-n)^{-3}$. Restricting to the observed points can only decrease relative entropy.
\end{proof}

For $f_0(t)=\e^{-t}$ and $f_p(t)=(1+t/(p-1))^{-p}$ the two densities have the same value at zero. For $p>2$, integrating the log ratio under $f_p$ gives $D(f_p\Vert f_0)=1/\{(p-1)(p-2)\}$. Theorem~\ref{th:main} and Pinsker's inequality imply that the power of any level-$\gamma$ Cox test against $nf_p$ is at most
\begin{equation}\label{eq:power}
 \gamma+\left[\frac{\mu L\{(1-n)^{-3}-(1-n)^{-1}\}}{2(p-1)(p-2)}\right]^{1/2}.
\end{equation}
In particular if $p/\sqrt L\to\infty$ with $n,\mu$ fixed, the excess power vanishes. This bound does not give a matching separation rate or explain low power at $p$ close to one.

\section{What can be learnt from two events?}\label{sec:etas}

\subsection{Conditional calibration}

An elementary member of the family \eqref{eq:bet} has two cells and $Q(x)=x_1-x_2$, $h=0$. Its score is zero unless the window contains exactly two points. It is $1$ when the points occupy the same cell and $-1$ otherwise. We can split the window in time or, for marked observations, divide its points into two classes according to a fixed function of time and mark.

Let $B$ be the number of disjoint windows containing exactly two points and let $D$ count the pairs occupying different cells. Under any Cox law, conditionally on the directing measure and the window totals, the points within each such window in random order are independent draws from the normalised restriction of the measure \citep[Proposition 3.8]{Last}. If the first cell has probability $a$, the probability of a split pair is $2a(1-a)\le1/2$. Conditional independence across windows gives the conservative one-sided $p$-value
\begin{equation}\label{eq:binom}
       p_{\rm split}=\PP\{\operatorname{Bin}(B,1/2)\ge D\}.
\end{equation}
It equals one for $B=0$. This calibration applies to fixed windows and cuts. For a fixed $q\in(1/2,1)$ the corresponding product in \eqref{eq:bet} is $(2q)^D(2-2q)^{B-D}$ with $\rho=2q-1$. Products at different scales can be averaged with fixed weights.

\subsection{The modified Omori response}

Consider the temporal epidemic-type aftershock sequence model \citep{Ogata}. In \eqref{eq:marked} take $\mu>0$, $\alpha\ge0$ and
\begin{equation}\label{eq:omori}
  Y=10^{\alpha(M-M_0)},\qquad g(t)=k(1+t/c)^{-p},\qquad k,c>0,\quad p>1 .
\end{equation}
The magnitude at birth is independent of the past. Under the Gutenberg--Richter law, $\PP(M-M_0>x)=10^{-bx}$ for $x\ge0$. Thus $\PP(Y>y)=y^{-b/\alpha}$ for $y\ge1$ and $\alpha>0$ \citep{SHS}. We may instead truncate the magnitude distribution at a finite upper bound. We assume $\E Y<\infty$ and $n=kc\E Y/(p-1)<1$.

\begin{corollary}\label{cor:etas}
The complete sequence of times in \eqref{eq:omori} has no Cox representation. With exponential decay $k\e^{-\beta t}$ and $k\E Y<\beta$, the complete sequence of times is Cox.
\end{corollary}
\begin{proof}
For $r=g/g(0)$ the ratio $r(s+u)/r(s)=(1+u/(c+s))^{-p}$ exceeds $r(u)$ for $s,u>0$. This violates Theorem~\ref{th:blind}. For an exponential kernel apply the Pareto result in Supplementary Material, \S S4, to the jump $kY$. For $\alpha=0$ both assertions follow from Theorem~\ref{th:main}.
\end{proof}

Since the violation is local, we may also impose a mainshock of known productivity $Y_0$ at the origin and use deterministic background $\mu+Y_0g(t)$ on $(0,T]$ with no random prehistory. Its direct children and independent background points alone are an inhomogeneous Poisson process. If each point reproduces, Theorem~\ref{th:blind} excludes Cox on every such interval. Even $0<p\le1$ is allowed in this finite experiment, since the expected contribution of generation $j$ is bounded by a constant times $(kT\E Y)^j/j!$.

\subsection{Discarding the magnitudes}

Call a point visible when its mark satisfies a fixed rule $V\in\{0,1\}$ with $\PP(V=1)>0$. For a lower magnitude threshold $M_d$ take $V=\ind_{\{M\ge M_d\}}$. The following result concerns the two visible times. It applies also when all times are retained.

\begin{theorem}\label{th:twotimes}
Suppose \eqref{eq:marked} holds with a nonzero bounded, integrable, completely monotone kernel continuous at zero. Assume $\mu>0$. At each birth draw a fresh pair $(Y,V)$ independently of the past, allowing dependence within the pair. Suppose $\E[(1-V)Y^2]<\infty$. Given the full history before a window and exactly two visible events in it, their times in random order have a distribution of the form
\begin{equation}\label{eq:iid}
                       \int P\otimes P\,\mathcal D(\dd P),
\end{equation}
where $\mathcal D$ is a probability law on probability measures on the window. For any fixed measurable partition of the window into two cells, the conditional split probability is strictly less than $1/2$.
\end{theorem}

In particular this holds for \eqref{eq:omori}, including an unbounded productivity distribution with infinite variance at any fixed finite lower magnitude threshold. The integrability condition concerns only invisible events. By ergodicity $D/B$ converges to a number strictly below $1/2$ for a repeated fixed time split, so \eqref{eq:binom} tends to one. The conditioning here is on the past and the count in one window. Conditioning on all subsequent counts as well would require a separate argument. For disjoint windows in time order, the product following \eqref{eq:binom}, in contrast, has expectation at most one by successive conditioning on the past. This distinction matters for interpreting a rejection.

\begin{proof}[Proof for complete observation and the Omori kernel]
Take the window $[0,T)$, and condition on the past. Write $b(s)=\mu+\sum_{t_i<0}Y_i g(s-t_i)$. This is bounded almost surely since $b$ is decreasing and $b(0)$ has finite mean. Put
\[
 q(s)=\int_0^{T-s}g(u)\dd u,\quad \ell(s)=\E\e^{-Yq(s)},\quad
 m(s)=\E[Y\e^{-Yq(s)}]/\ell(s).
\]
The mean $m(s)$ increases weakly with $s$ by exponential tilting. By \eqref{eq:jan} the symmetrised density, up to a constant, is
\begin{equation}\label{eq:twofull}
 \ell(s)\ell(t)\{b(s)b(t)+b(s\wedge t)m(s\wedge t)g(|s-t|)\}.
\end{equation}
We express it as an integral of products $v(s)v(t)$ with $v\ge0$. Such representations are closed under products, nonnegative sums and integration. The factor $m(s\wedge t)$ has one by integrating $\ind_{\{x\le s\}}\ind_{\{x\le t\}}$ against $\dd m(x)$ with an initial mass $m(0)$. For $a>0$ use
\[
 \e^{-a|s-t|}=\int_{-\infty}^{s\wedge t}2a\e^{-a(s-x)}\e^{-a(t-x)}\dd x.
\]
This handles $g(|s-t|)$ by its exponential mixture. For each pre-window point of age $z$, observe that
\[
 \frac{g(z+(s\wedge t))g(|s-t|)}{g(z+s)g(z+t)}
  =\exp\left\{\int_0^{z+(s\wedge t)}\frac{p\,\dd x}{c+x+|s-t|}\right\}.
\]
Inside the integral the upper limit gives two indicators. Write the reciprocal as a Laplace integral and use the preceding exponential identity. Expanding the outer exponential in its nonnegative series gives the required representation. Normalise each $v$ by its integral, absorbing the squared integral into the mixing measure. Tonelli's theorem and normalisation of the density give \eqref{eq:iid}.

For strictness take the function $w$ equal to $1$ on one cell and $-1$ on the other. The contribution from $\mu m(0)\ell(s)\ell(t)g(|s-t|)$ to the expected product $w(s)w(t)$ is strictly positive. Each exponential kernel has strictly positive Fourier transform and $\ell w$ extended by zero is nonzero in $L^2$. All other contributions are nonnegative. The general proof, including hidden events, is in Supplementary Material, \S S5.
\end{proof}

\subsection{Keeping the magnitudes}

Under a Cox law on time and magnitude a pair must again satisfy \eqref{eq:iid} on that product space. In the earthquake model a larger first magnitude can increase the chance that the second point is a descendant. We can exploit this asymmetry even when the genealogy is unknown.

Let $F$ be the magnitude law and $F_d$ its restriction to $M\ge M_d$, normalised to unit mass. Define $Q(a)$ by
\begin{equation}\label{eq:Q}
 Q(a)=\int_0^a g(v)\left(1-\E_F[\ind_{\{M<M_d\}}\e^{-YQ(a-v)}]\right)\dd v .
\end{equation}
A parent of productivity $Y$ has no visible descendant by age $a$ with probability $\exp\{-YQ(a)\}$. This follows by conditioning on each Poisson offspring branch \citep{Saichev}. The Lipschitz bound $\E Y$ inside the convolution gives uniqueness on bounded intervals by Gronwall's inequality. Write $F_{d,s}$ for $F_d$ tilted by $\exp\{-YQ(T-s)\}$ and normalised.

\begin{proposition}\label{prop:pair}
In the stationary model \eqref{eq:marked} let $\mu>0$, $Y=10^{\alpha(M-M_0)}$, $\alpha>0$, and let $g$ be continuous, nonnegative and positive on a set of lags of positive measure in $(0,T)$. Assume that $F_d$ is absolutely continuous with a continuous positive density in the interior of its support interval. For $r$ sufficiently close to $1/2$ from below, label a visible event at time $s$ high if its magnitude exceeds the upper $r$-quantile of $F_{d,s}$. Conditional on a visible pair, the probability of different labels exceeds $1/2$. Thus the marked law is not Cox and \eqref{eq:binom} is consistent for this fixed cut.
\end{proposition}

\begin{proof}
For ordered visible times $s<t$ the conditional law of the two marks given no other visible points is proportional to
\begin{equation}\label{eq:twovis}
       (a_{st}+b_{st}Y_1)F_{d,s}(\dd M_1)F_{d,t}(\dd M_2).
\end{equation}
The coefficient $a_{st}\ge0$ includes pairs with a common invisible ancestor. The term $b_{st}Y_1$ comes from selecting the unique child branch of the first point that contains the second. It is positive wherever $g(t-s)>0$, up to null sets. The expansion of the family generating functional in \S S5 gives the two coefficients explicitly. In the complete catalogue this formula follows directly from \eqref{eq:jan}.

The marks are therefore conditionally independent. The second label has probability $r$ of being high. For the first it is $r+\Delta_{st}(r)$, where
\[
 \Delta_{st}(r)=\frac{b_{st}\operatorname{cov}_{F_{d,s}}(Y,\ind_{\{\text{high at }s\}})}
                           {a_{st}+b_{st}\E_{F_{d,s}}Y}.
\]
Its average $\Delta(r)$ over ordered pair times is continuous by dominated convergence and strictly positive at $1/2$. The split probability for $r=1/2-\delta$ is therefore $1/2+2\delta\{\Delta(r)-\delta\}$. This exceeds $1/2$ for small positive $\delta$. The ergodic theorem proves consistency.
\end{proof}

The cut in Proposition~\ref{prop:pair} depends on the alternative. A countable collection of rational piecewise linear cuts, dense on the window, suffices without fitting a model. Indeed the tilted quantile is continuous and ties have probability zero, so some fixed approximation preserves the strict inequality. Assign positive summable testing levels to the cuts with sum $\gamma$ and test a growing initial segment. The union bound controls size and the successful cut is eventually included. The simulations below assess the loss from using a single simple cut.

\section{Size and power}\label{sec:numeric}

We simulated 1000 independent records in each of 25 settings. Each record gives three nested observation intervals with expected counts of 1000, 5000 and 20\,000 before any recording losses. The mean rate is 0.1 per unit time and the test windows have length two. For Hawkes processes we sampled stationary families meeting the interval, including those rooted before time zero. Supplementary Material, \S S6, gives the sampling argument. It also applies when the mean offspring delay is infinite.

We used exponential delays of mean one, the Omori densities $f_p$ of \S\ref{sec:test} with $p=1.3,2$, and a triangular delay $1+0.05(U_1+U_2)$ with independent uniform $(0,1)$ variables. Branching ratios were $n=0.25,0.50,0.75$, with $\mu=0.1(1-n)$. Constant productivity was used for all four delay laws. For the exponential and both Omori densities we also simulated \eqref{eq:marked} with $M-M_0$ drawn from the Gutenberg--Richter law with $b=1$ truncated to $[0,2]$, $\alpha=0.8$ and $g=n f/\E Y$ for delay density $f$. In the constant-productivity simulations we attached magnitudes from the same law independently. The random-rate control has a constant Poisson rate over ten consecutive windows, redrawn independently for each such group from a gamma law of shape $0.5$ and scale $0.2$.

For times alone we compared the equal-half test \eqref{eq:binom} with a finite implementation of \eqref{eq:bet}. Both use two cells per window. For the latter we formed the empirical matrices of degrees one and two, with all three shifts, and the unshifted matrix restricted to homogeneous polynomials of degree one. The eigenvector corresponding to the smallest eigenvalue of each training matrix gives a candidate $Q$. We selected the vector and stake with the largest training log product, allowing the choice of no bet. Only the second half of the record contributes to the reported e-value. Both tests are evaluated separately at level $0.05$.

\begin{table}[tb]
\centering\small
\caption{Rejection frequencies using times only. The column headings give the expected number of events in thousands before recording losses. The exponential, Omori and delayed responses here have constant productivity and $n=0.50$. The last two rows start from a Poisson process and impose a blind interval after each recorded event.}\label{tab:sim}
\medskip
\begin{tabular}{lrrrrrr}\hline
 &\multicolumn{3}{c}{Equal halves}&\multicolumn{3}{c}{Fitted polynomial}\\
\cline{2-4}\cline{5-7}
 &1&5&20&1&5&20\\ \hline
Poisson & 0.039 & 0.043 & 0.048 & 0.000 & 0.005 & 0.002\\
Gamma Cox & 0.032 & 0.045 & 0.038 & 0.000 & 0.000 & 0.004\\
Exponential & 0.000 & 0.000 & 0.000 & 0.000 & 0.002 & 0.000\\
Omori, $p=1.3$ & 0.000 & 0.000 & 0.000 & 0.000 & 0.000 & 0.000\\
Omori, $p=2$ & 0.000 & 0.000 & 0.000 & 0.000 & 0.001 & 0.000\\
Delayed & 1.000 & 1.000 & 1.000 & 0.988 & 1.000 & 1.000\\
Blind time 0.10 & 0.169 & 0.629 & 0.989 & 0.013 & 0.080 & 0.534\\
Blind time 0.25 & 0.652 & 1.000 & 1.000 & 0.118 & 0.664 & 0.976\\
\hline\end{tabular}
\end{table}

The difference between delayed and Omori responses is particularly clear in Table~\ref{tab:sim}. A parent and its direct child falling in the same window necessarily occupy different halves for the delayed response. With $n=0.50$ and 20\,000 expected events the pooled fraction of split pairs was $0.813$. Under Omori decay with $p=1.3$ it was $0.359$. Even the fitted polynomials rarely rejected for either Omori density. Theorem~\ref{th:test} allows both resolution and degree to increase. Its consistency gives little guidance on the sample size required for these two alternatives. With 1000 replicates, the Monte Carlo standard error at a rejection probability of $0.05$ is $0.0069$, and zero rejections give a one-sided 95\% upper confidence bound of $0.0030$.

\begin{figure}[tb]
\centering\includegraphics[width=.93\linewidth]{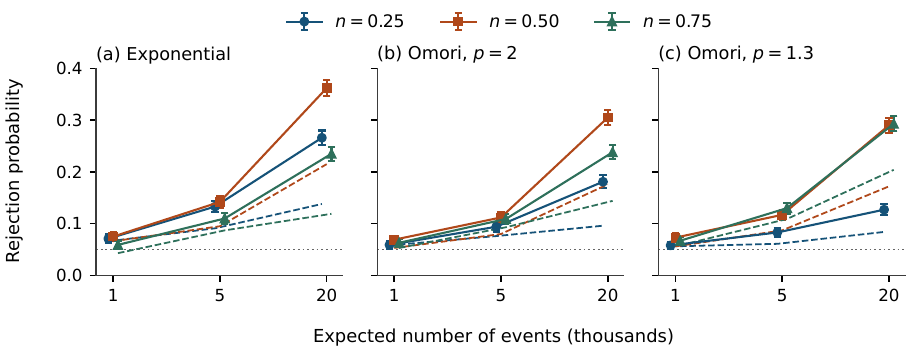}
\caption{Tests using the magnitudes of pairs. Solid lines give rejection frequencies for the upper $0.4$ tail of the tilted distribution using the generating parameters. Bars indicate one Monte Carlo standard error. Dashed lines use the fixed cut $M_0+0.30$ and the dotted line gives the nominal level. Each point uses 1000 records.}\label{fig:power}
\par\smallskip{\footnotesize\raggedright Alt text: Three panels show rejection frequencies for exponential and two Omori responses. With 20\,000 expected events the tilted cut gives power between 0.127 and 0.362. Power depends nonmonotonically on the branching ratio.\par}
\end{figure}

For pairs with magnitudes we used a fixed cut at $M_0+0.30$ and a second cut giving an upper tail probability of $0.4$ under $F_{d,s}$ with the true parameters and $M_d=M_0$. The latter is a benchmark, since the parameters are usually unknown. For $n=0.50$ and 20\,000 expected events, replacing the fixed cut by the model-based cut raised the rejection frequency from $0.172$ to $0.290$ for $p=1.3$, and from $0.215$ to $0.362$ for exponential decay (Fig.~\ref{fig:power}). The cuts differ in both their tail probability and their time dependence. A fixed cut at upper tail probability $0.4$ under the birth law gave $0.082$ and $0.026$, respectively, on the same records. For exponential decay the times alone have an exact Cox representation. Increasing $n$ has two effects. It can increase the dependence of a pair on the first magnitude, but can also reduce the number of windows containing just two events. For the exponential response this mean number fell from 2075 at $n=0.50$ to 1298 at $n=0.75$.

\section{Southern California earthquakes}\label{sec:california}

We analysed the Southern California Seismic Network catalogue from 1 January 1981 to 1 January 2026 UTC, excluding the right endpoint \citep{Caltech,SCEDC}. We retained local earthquakes between $32^\circ$ and $37^\circ$ N, $122^\circ$ and $114^\circ$ W, with depths from 0 to 40 km. The catalogue contains 115\,914 events with reported magnitudes at least 2, of which 11\,425 have magnitude at least 3. We use these events as recorded. Detection varies over time and the loss of small events immediately after a large one can affect estimates of clustering \citep{Hainzl}. The network also reports incomplete review of the 2019 Ridgecrest sequence below magnitude 2.5 \citep{History}.

For each of four magnitude thresholds $M_d$ we used windows of length $2^j$ seconds, $j=2,\ldots,17$, starting at the beginning of the catalogue. Incomplete final windows were dropped. We examined two splits, at the temporal midpoint and at magnitude $M_d+0.30$. Table~\ref{tab:catalogue} gives the smallest time-split $p$-value at each threshold. We multiplied each raw value by $4\times16\times2=128$, capped at one, to cover both searches. The thresholds are nested and the scales overlap. Bonferroni's inequality does not require independence. This comparison is exploratory.

\begin{table}[tb]
\centering\small
\caption{Time splits in the recorded catalogue. $B$ counts windows with two points and $D$ counts those with one point in each half. The final column covers all 128 comparisons at the original time origin.}\label{tab:catalogue}
\medskip\begin{tabular}{rrrrrrr}\hline
$M_d$ & Events & Seconds & $B$ & $D$ & Raw $p$ & Adjusted $p$\\\hline
2.0&115\,914&32&2608&1411&$1.50\,10^{-5}$&0.00192\\
2.5&38\,312&16&486&286&$5.56\,10^{-5}$&0.00711\\
3.0&11\,425&16&167&106&$3.09\,10^{-4}$&0.0396\\
3.5&3605&16&55&38&$3.23\,10^{-3}$&0.413\\\hline
\end{tabular}
\end{table}

\begin{figure}[tb]
\centering\includegraphics[width=.88\linewidth]{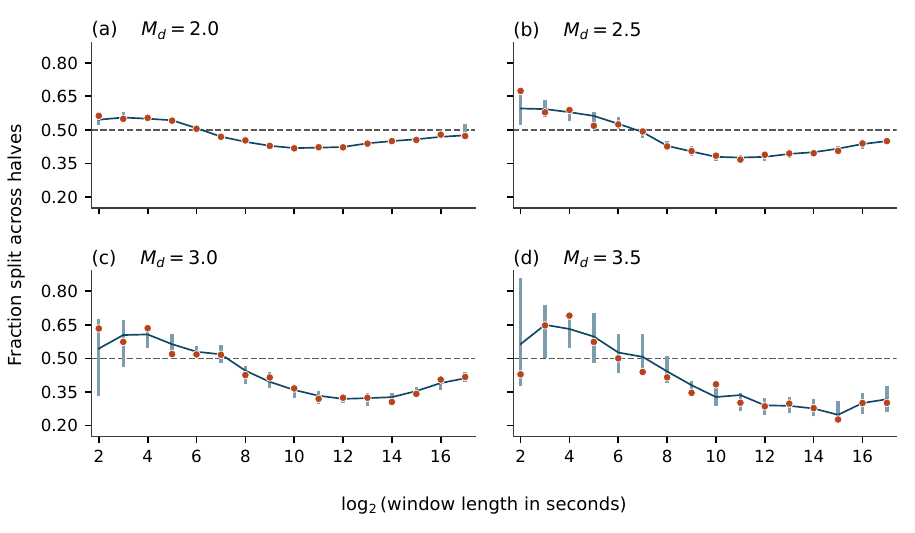}
\caption{Fraction of pairs split across the temporal midpoint in Southern California. Dots use the original clock origin. Lines and vertical ranges give the median and extremes over 16 origins. The horizontal dashed line is the upper bound on the conditional split probability under the Cox hypothesis.}\label{fig:catalogue}
\par\smallskip{\footnotesize\raggedright Alt text: Four panels show the fraction split for thresholds from 2 to 3.5. The fraction often exceeds one half in windows of 16 or 32 seconds, falls below one half at longer scales and varies more with the origin at higher thresholds.\par}
\end{figure}

At $M_d=3$, 106 of 167 pairs in 16-second windows were split. At 32 seconds this fraction fell to $122/235$ and the unadjusted $p$-value was $0.301$. No magnitude split gave a rejection. We examined the dependence on the time origin by shifting it through $0,1/16,\ldots,15/16$ of a window and keeping only complete windows. At $M_d=3$ the 16-second fraction ranged from $0.547$ to $0.648$ (Fig.~\ref{fig:catalogue}). These shifts are sensitivity checks, not independent replications. Averaging the likelihood factors over all origins and scales at this threshold gave an e-value of $3.26$, below the level-$0.05$ threshold of 20. The treatment of the time origin thus affects the strength of the evidence.

The sign of this effect is instructive. Clustering within a half-window reduces the split fraction. A deficit of very short separations can increase it. To measure this effect we suppressed all points for a fixed time after each recorded point of a homogeneous Poisson process. Missed points did not prolong the interval. A blind time of only $5\%$ of a window gave a rejection frequency of $0.989$ at 20\,000 expected input events (Table~\ref{tab:sim}). This calculation is a control for a possible observation effect. We have no estimate here of a corresponding blind time for the network. By Theorem~\ref{th:twotimes} an excess of split pairs is not the expected signature of the Omori model under a fixed magnitude threshold either.

\section{Discussion}

The response to one event determines whether a stationary linear Hawkes law can also be generated by a random Poisson rate. With exponential decay an arrival updates the conditional distribution of that rate, producing the same jump as in the branching construction. For the modified Omori response the complete sequence of event times admits no Cox representation.

Consider a window containing exactly two recorded earthquakes. Under the modified Omori law their times, taken in random order, have the mixture representation \eqref{eq:iid} required of a Cox process. This property of pairs persists when we impose a fixed magnitude threshold (Theorem~\ref{th:twotimes}). When productivity increases with magnitude, we can choose a time-dependent magnitude cut such that the probability of observing one event on each side exceeds the Cox bound of $1/2$ (Proposition~\ref{prop:pair}).

Excluding a Cox law for the recorded catalogue does not identify a causal genealogy. A conclusion about stress transfer also requires a model for the observation of events following a large earthquake.

\section*{Supplementary material}
The supplementary material contains the remaining proofs, extensions to finite types and random productivities, the stationary sampling algorithm and numerical results for all parameter settings.

\section*{Data availability}
The annual earthquake files are available from the Southern California Earthquake Data Center \citep{SCEDC}.

\clearpage
\setcounter{section}{0}
\setcounter{table}{0}
\renewcommand{\theHsection}{supp.\arabic{section}}
\renewcommand{\theHtable}{supp.\arabic{table}}
\renewcommand{\theHequation}{supp.\arabic{section}.\arabic{equation}}
\renewcommand{\theHtheorem}{supp.\arabic{section}.\arabic{theorem}}
\renewcommand{\thesection}{S\arabic{section}}
\renewcommand{\thetable}{S\arabic{table}}
\begin{center}
{\large\bfseries Supplementary material for\par}
{\Large\bfseries When is a Hawkes process a Cox process?\par}
\medskip{\scshape Giuseppe Petrillo}\par
\end{center}
\noindent Numbers without an S refer to the main article. We use its notation throughout.

\section{Stationary directing measure and filter}
\noindent We prove Proposition~2.1 of the article.
\begin{proof}
We have $\Psi'(z)=\beta-k+\beta\log(1+kz)$, so both $\Psi'$ and $\Phi$ are Bernstein functions. Write $B(z)=k^{-1}\log(1+kz)$ and let $G_m$ be the Gamma law of mean $m>0$ with transform $\exp[-mB(z)]$. Start $X$ with law $G_m$ and, conditionally on $X$, generate Poisson observations at rate $X_t$.

Taking $q=1$ in (2.1) gives
\begin{equation}\label{eq:filter}
 \E_{G_m}\exp\left(-zX_t-\int_0^t X_s\dd s\right)
 =\exp\left(-\int_0^t m_s\dd s-m_tB(z)\right),
\end{equation}
where $m_t=\mu+(m-\mu)\e^{-\beta t}$. To check the identity, note that $\frac{\mathrm d}{\mathrm dt} B(v_t)=1-\beta B(v_t)$ and $\Phi(v_t)=\beta\mu B(v_t)$. At $z=0$, \eqref{eq:filter} gives the probability of no observation. Dividing by this probability gives the conditional law $G_{m_t}$.

At an arrival, the law of $X$ at that instant is weighted by the rate. More precisely, the joint law of the first observation time and the state there is
\[
 \exp\left(-\int_0^t m_s\dd s\right)xG_{m_t}(\dd x)\dd t .
\]
This follows by conditioning on the path of $X$. Since $xG_{m_t}(\dd x)/m_t=G_{m_t+k}(\dd x)$, the updated mean is $m_t+k$. Iterating the survival and arrival calculations gives the intensity
\begin{equation}\label{eq:start}
 \lambda_t^{(m)}=\mu+(m-\mu)\e^{-\beta t}
                     +\sum_{0<t_i<t}k\e^{-\beta(t-t_i)}
\end{equation}
and the Gamma filter up to any finite time. This iteration can be made at fixed ordered times by multiplying the killed transition kernels in \eqref{eq:filter} by the coordinate $x$ at each observation.

For stationarity let $\pi$ be the stationary law of the Hawkes rate, using the right-continuous state with jumps of size $k$ and its left limit as predictable intensity. For a test function $f$ its generator is
\[
  \mathcal A f(x)=\beta(\mu-x)f'(x)+x[f(x+k)-f(x)] .
\]
Integrating $\mathcal A\e^{-ux}$ against $\pi$ and using the value of the transform at zero gives
\[
 -\log\int\e^{-ux}\pi(\dd x)
    =\int_0^u\frac{\beta\mu w}{\beta w+\e^{-kw}-1}\dd w .
\]
At $u=B(z)$ the change of variable $w=B(v)$ gives $\int_0^z\Phi(v)/\Psi(v)\dd v$. Hence $\int G_m\,\pi(\dd m)$ is the invariant law of $X$. Starting with this mixture gives the stationary Hawkes law on every bounded interval, proving (1.2).

To identify the filter with an infinite past, start a stationary copy at $-T$ and use the mixture variable $m$ there. Given just the observations in $(-T,0)$, the conditional transform of $X_0$ is obtained by averaging $\exp[-B(z)\lambda_0^{(m)}]$ over the posterior law of $m$, with \eqref{eq:start} translated by $-T$. Dropping the initial correction changes this conditional transform in $L^1$ by at most $B(z)\e^{-\beta T}\int |m-\mu|\pi(\dd m)$. The truncated sum increases to the stationary shot noise. Conditional martingale convergence therefore gives the stated filter.
\end{proof}

An arrival increases the predicted rate by $k$ although the state equation for $X$ contains no observed points. In fact the variance under $G_m$ is $km$, so the increase equals the conditional variance divided by the conditional mean. The case $g\equiv0$ has the deterministic directing measure $\mu\dd t$.

\section{Necessity with hidden productivities}
\noindent We prove Theorem~4.2 of the article.
\begin{proof}
The zero case was treated after Lemma~3.2. Take $k=g(0)>0$ and $r=g/k$. We prove that the Cox assumption implies existence of a vector satisfying (3.4) for each grid of diameter less than the first zero of $r$. This suffices by Lemma~4.1 and the proof of Theorem~1.1.

Append one time $t_*$ strictly between $t_d$ and $T$ so close to $t_d$ that $r(t_*-t_i)>0$ for every $i$. Use Lemma~3.2 for the augmented grid, and write $(X,X_*)$ for its random vector. Fix $m\in\Nzero^d$, write $v=t^{[m]}$ and set $a(t)=b(t)/k$. Let
\begin{align*}
 W_m&=\prod_{\ell=1}^{|m|}\left(a(v_\ell)+
     \sum_{j<\ell}r(v_\ell-v_j)Y_j\right)
     \exp\left(-\sum_{\ell=1}^{|m|}q(v_\ell)Y_\ell\right),\\
 H_m&=a(t_*)+\sum_{\ell=1}^{|m|}r(t_*-v_\ell)Y_\ell .
\end{align*}
The product in $W_m$ is one for $m=0$. Repeating the last time $j$ times and conditioning on the first new mark gives
\begin{align}
 \E [X^m X_*^j]&=\E_F[W_m P_j(H_m)],\label{eq:extra}\\
 P_0(b)&=1,\qquad P_{j+1}(b)=b\,\E_F[\e^{-q_*Y}P_j(b+Y)],\quad
 q_*=q(t_*).\notag
\end{align}
Let $f$ solve $f'=L_Y(q_*+f)$, $f(0)=0$. Since $0<f'\le1$, the solution exists on $[0,\infty)$ and increases to infinity. A finite limit would give a strictly positive limiting derivative. For $D_b(x)=\exp[-bf(x)]$,
\[
        D'_b(x)=-b\,\E_F[\e^{-q_*Y}D_{b+Y}(x)] .
\]
Thus $D_b^{(j)}(0)=(-1)^jP_j(b)$ and
\begin{equation}\label{eq:last}
 \E [X^m\e^{-xX_*}]=\E_F[W_m\e^{-H_m f(x)}],\qquad x\ge0 .
\end{equation}
We justify this use of the derivatives. Since $q_*>0$, the equation for $f$ is analytic near zero. Moreover $\E_F[W_m\e^{\eta H_m}]<\infty$ for sufficiently small $\eta>0$ by the factors $q(v_\ell)>0$. The right-hand side of \eqref{eq:last} is therefore analytic near zero. At argument $-x$ for small $x>0$ its series has nonnegative coefficients in $x$ by \eqref{eq:extra}. Monotone convergence identifies the sum as $\E[X^m\e^{xX_*}]<\infty$. Hence the two sides agree near zero. Both are real analytic on $(0,\infty)$, which proves \eqref{eq:last}.

Tilt the joint law of $(X,X_*)$ by $\exp[-x X_*+a(t_*)f(x)]$, normalised by \eqref{eq:last} at $m=0$. Under this law set
\[
 u_i(x)=q(t_i)+r(t_*-t_i)f(x),\qquad
 Z_i(x)=X_i/L_Y(u_i(x)).
\]
By \eqref{eq:last}, the mixed moments of $Z(x)$ equal the expectation of the product of successive normalised rates in $W_m$, with each mark at $t_i$ independently drawn from
\[
          \frac{\e^{-u_i(x)y}F(\dd y)}{L_Y(u_i(x))}.
\]
All $u_i(x)$ tend to infinity. For any $\delta>0$ the mass above $1+\delta$ is exponentially small relative to the mass below $1+\delta/2$, which is positive by the essential infimum assumption. These tilted laws are stochastically dominated by the corresponding laws at $x=0$, since the density ratio is decreasing in $y$. The latter laws have moments of every order. Thus each tilted mark converges to one in all moments. The limiting product of rates is precisely (3.4). As in Lemma~3.2, tightness and uniform integrability yield a vector realizing all the limiting moments.
\end{proof}

The auxiliary time in the proof is needed because the event times do not identify their individual productivities. The tilt acts on a hypothetical mixing vector. In particular the argument does not identify the projected intensity with the intensity obtained by setting $Y=1$.

\section{Finitely many types}\label{sec:types}

Suppose the observed points have types in $\{1,\ldots,D\}$. In this section the predictable intensities are
\begin{equation}\label{eq:multi}
 \lambda_i(t)=\mu_i+\sum_{j=1}^D\int_{(-\infty,t)}g_{ij}(t-s)N_j(\dd s).
\end{equation}
The second index denotes the type of the parent. Assume $\mu_i>0$, all kernels continuous, nonnegative and integrable, and $\rho(\int_0^\infty g(t)\dd t)<1$, where $\rho$ is the spectral radius. We consider the stationary process of finite mean intensities without simultaneous arrivals. The Cox property here concerns time and type jointly.

\begin{theorem}\label{th:multi}
The process \eqref{eq:multi} is Cox if and only if the types can be partitioned into independent blocks with no excitation between them, such that in each block
\begin{equation}\label{eq:block}
 \mu_i=\mu_*p_i,\qquad
 g_{ij}(t)=k_*p_i\e^{-\beta_*t},\qquad
 \sum_i p_i=1,\quad p_i>0,\quad 0\le k_*<\beta_* .
\end{equation}
The parameters can differ between blocks.
\end{theorem}

\begin{proof}
The argument of Lemma~3.1 applies to all types together, since the expected total size of each family is finite by the spectral radius assumption. The proof of Lemma~3.2 now uses small intervals with a prescribed type in each and no other points of any type. For a point of type $j$ at time $t$ the survival factor to remove is
\[
         \exp\left(-\sum_i\int_0^{T-t}g_{ij}(u)\dd u\right).
\]
After removal, the moments are products of successive intensities evaluated on the prescribed sequence of types. This holds even for zero diagonal kernels since there are no unbounded marks in \eqref{eq:multi}.

Using one type $i$ throughout proves that $g_{ii}$ is zero or $k_i\e^{-\beta_i t}$ with $k_i>0$. Indeed the scalar necessity argument uses only these moments. If $g_{ii}=0$, the local variable of type $i$ after correction has variance zero. Using the two possible orders of a pair of types gives $\mu_j g_{ij}(s)=\mu_i g_{ji}(s)=0$ for every $s>0$. These types are isolated.

For the other types divide each corrected variable by its own $k_i$. A sequence of types $i_1,\ldots,i_d$ then has moments (3.4) with
\[
      a_\ell=\mu_{i_\ell}/k_{i_\ell},\qquad
      R_{\ell h}=g_{i_\ell i_h}(t_\ell-t_h)/k_{i_\ell}\quad(h\le\ell).
\]
Take first type $j$ and all subsequent types $i$. Lemma~4.1, with $v=g_{ij}/k_i$ and $r(t)=\e^{-\beta_i t}$, followed by $s\downarrow0$, gives
\[
          g_{ij}(t)=k_i A_{ij}\e^{-\beta_i t},\qquad A_{ii}=1 .
\]

It remains to determine $A$. For three times, $P_{21}=R_{21}$ and $P_{31}=R_{31}-R_{32}R_{21}$. In the order $j,i,j$ let both lags tend to zero. Nonnegativity and the first column bound in Lemma~3.3 imply
\[
   1-A_{ji}A_{ij}\ge0,\qquad A_{ij}+1-A_{ji}A_{ij}\le1 .
\]
Thus $A_{ij}>0$ implies $A_{ji}\ge1$, and reversal gives $A_{ij}=A_{ji}=1$. In the order $j,\ell,i$, the same limit gives $A_{ij}\ge A_{i\ell}A_{\ell j}$. Consequently the positive entries form complete blocks.

On a link, $R^{-1}a\ge0$ for both orders of two types at vanishing lag gives $\mu_i/k_i=\mu_j/k_j$. For the order $j,j,i$ with lags $s,u>0$, $P_{31}\ge0$ gives $\e^{-\beta_i s}\ge\e^{-\beta_j s}$. Reversing the roles gives equality. Now take $k_*=\sum_i k_i$, $\mu_*=\sum_i\mu_i$ within the block and $p_i=k_i/k_*$. The only nonzero eigenvalue of its integrated kernel is $k_*/\beta_*$, proving \eqref{eq:block}.

Conversely, assign independent types with probabilities $p_i$ to the events of a scalar exponential Hawkes process in each block. This gives \eqref{eq:multi}. By Proposition~2.1 its type-specific directing measures are $p_iX_t\dd t$. Taking independent blocks proves sufficiency.
\end{proof}

Thus a nonzero block has identical columns of response functions. Rank one alone does not suffice. The type of an observed point in such a block carries no information on the subsequent evolution of the total rate.

\section{Exponential response with selective observation}\label{sec:jumps}

For a fixed exponential decay we can determine exactly which jump distributions permit a Cox representation. We include incomplete observation at this stage. At each event draw an independent copy of a pair $(J,V)$, independent of the past, with $J\ge0$ and $V\in\{0,1\}$. The complete rate and the observed process are
\begin{equation}\label{eq:obs}
 \lambda_t=\mu+\sum_{t_i<t}J_i\e^{-\beta(t-t_i)},\qquad
 N_v=\sum_i V_i\delta_{t_i}.
\end{equation}
Here $J$ and $V$ may be dependent. Even a point with $V=0$ contributes to $\lambda_t$. Throughout the section $\mu>0$, $0<\E J<\beta$, $p_v=\PP(V=1)>0$ and the complete process is stationary. We assume no positive lower bound on $J$.

Define
\begin{equation}\label{eq:BB}
 L(u)=\E\e^{-uJ},\qquad L_v(u)=\E[V\e^{-uJ}],\qquad
 z=\int_0^u\frac{\dd w}{L_v(w)},\quad u=B(z).
\end{equation}
The inverse is defined on the positive half-line and satisfies $B'=L_v(B)$, $B(0)=0$. Set
\begin{equation}\label{eq:mechanisms}
 \Psi(z)=\frac{\beta B(z)+L(B(z))-1}{L_v(B(z))},
 \qquad \Phi(z)=\beta\mu B(z).
\end{equation}

\begin{theorem}\label{th:jumps}
The law of $N_v$ in \eqref{eq:obs} is Cox if and only if $\Psi''$ is completely monotone on $(0,\infty)$. When this holds, a directing measure is $X_t\dd t$ with $X$ the stationary CBI process of mechanisms \eqref{eq:mechanisms}.
\end{theorem}

The necessity in this statement concerns every possible directing measure. In particular we do not assume that the rate of a Cox representation would have to be an affine process. We first derive the equations for the count generating functional. Then we use positivity of two local masses to test the only possible joint transform.

\subsection{The count generating functional and sufficiency}

The complete state has deterministic motion $\dot x=\beta(\mu-x)$ between jumps. With a constant weight $h$ at visible points the weighted backward operator on a smooth function $f$ is
\[
 \mathcal A_h f(x)=\beta(\mu-x)f'(x)+
 x\{\E[(1-V+hV)f(x+J)]-f(x)\}.
\]
This follows by conditioning on the next arrival and its mark. For a step function $0\le h\le1$ on $[0,T]$, the transform, given the initial state $x$, is
\begin{equation}\label{eq:back}
 \E_x\prod_{t_i\in N_v\cap[0,T]}h(t_i)
             =\exp[-xu(T)-w(T)] ,
\end{equation}
where, in backward time $\tau$,
\begin{align}
 \dot u&=1-L(u)+(1-h(T-\tau))L_v(u)-\beta u,\label{eq:ode}\\
 \dot w&=\beta\mu u,\qquad u(0)=w(0)=0.\notag
\end{align}
Indeed, substitution into the backward equation gives \eqref{eq:ode} on each interval of constancy. For verification, the product of the weights up to the current time times the proposed conditional transform for the remaining time is a bounded local martingale. The state used in this verification includes the jump at the current time.

The change of variable \eqref{eq:BB} turns \eqref{eq:ode} into
\begin{equation}\label{eq:trans}
 \dot z=1-h(T-\tau)-\Psi(z),\qquad
 \dot w=\Phi(z),\qquad z(0)=w(0)=0.
\end{equation}
Since $L_v$ is completely monotone, the operation $f\mapsto-L_v f'$ preserves complete monotonicity. Applying it repeatedly to $L_v$ proves that $B'=L_v(B)$ is completely monotone. Hence $B$ and $\Phi$ are Bernstein functions. Also $\Psi(0)=0$ and
\[
          \Psi'(0+)=\beta-\E J>0,\qquad \Phi'(0+)=\beta\mu p_v .
\]
If $\Psi''$ is completely monotone, $\Psi'$ is a Bernstein function. The mechanisms are therefore admissible.

Let $\lambda_0$ have the stationary complete rate distribution and put $H(z)=\E\exp[-\lambda_0 B(z)]$. Applying $\mathcal A_1$ to the exponential as in Proposition~2.1 gives
\begin{equation}\label{eq:H}
 -\log H(z)=\int_0^{B(z)}\frac{\beta\mu w}{\beta w+L(w)-1}\dd w
           =\int_0^z \frac{\Phi(y)}{\Psi(y)}\dd y .
\end{equation}
The integrand on the right has a finite limit at zero. Equations (2.1) and (2.2) show that the Cox process directed by $X_t\dd t$, where $X$ is the stationary CBI process, has the same functional $H(z(T))\e^{-w(T)}$ as \eqref{eq:back}. This proves sufficiency. With $V=1$ and $J=k$, \eqref{eq:mechanisms} reduces to (2.3).

\subsection{What two short intervals determine}

For $t,r\ge0$ write
\[
 \partial_t F_t(r)=-\Psi(F_t(r)),\quad F_0(r)=r,\qquad
 W_t(r)=\int_0^t\Phi(F_a(r))\dd a .
\]
These definitions use only the ordinary differential equation. The inequality $\beta u+L(u)-1\ge(\beta-\E J)u$ ensures $\Psi(z)\ge0$. The functions are locally Lipschitz at zero and analytic at positive arguments.

\begin{lemma}\label{lem:pulses}
If $N_v$ has directing measure $\Xi$, then for each $t>0$ there is a nonnegative pair $(A,C)$ with
\begin{equation}\label{eq:pulses}
       \E\e^{-sA-rC}=H(s+F_t(r))\e^{-W_t(r)},\qquad s,r>0 .
\end{equation}
The law of $A$ has transform $H$, is independent of the choice of $t$ and has unbounded support.
\end{lemma}

\begin{proof}
Take $A_\epsilon=\Xi([0,\epsilon))/\epsilon$ and $C_\epsilon=\Xi([t,t+\epsilon))/\epsilon$, with $0<\epsilon<t$. Their means are the finite intensity of $N_v$. For $0<s,r<\epsilon$ their joint Laplace transform is obtained from \eqref{eq:trans} with $1-h$ equal to $s/\epsilon$ and $r/\epsilon$ on the respective intervals, and zero elsewhere.

For fixed $\epsilon$ we need this differential equation formula at arbitrarily large positive $s,r$. The Laplace transform is real analytic there. To see the same property for the formula, consider the last interval in chronological order, traversed first in backward time. Write $b=r/\epsilon$. Starting from zero, the solution after this interval is given by
\[
       \epsilon=\int_0^{z_*}\frac{\dd z}{b-\Psi(z)},\qquad
       w_*=\int_0^{z_*}\frac{\Phi(z)\dd z}{b-\Psi(z)} .
\]
The denominator is positive on the whole integration interval because the flow cannot reach an equilibrium in finite time. Near any such pair $(b,z_*)$ the integrals are analytic in $b$ by uniform expansion of the denominator, and in the positive upper limit by analyticity there. The first integral has positive derivative in $z_*$. The implicit function theorem and analytic dependence of the subsequent flow from a positive state give the required extension. This argument avoids assuming any exponential moment of $J$. We continue the differential equation formula alone, without taking any negative observation weights.

For fixed $s,r$ the backward trajectory stays in $[0,s+r]$. Each short interval adds its prescribed mass to $z$ with an $O(\epsilon)$ error and contributes $O(\epsilon)$ to $w$. The intervening flow has length $t-\epsilon$. Passing to a weakly convergent subsequence of the two masses gives \eqref{eq:pulses}.

Letting $r$ decrease to zero gives $H(s)$. Since $B$ is Bernstein, $\exp[-xB(s)]$ is the Laplace transform of a nonnegative variable with mean $xp_v$ for each $x>0$. The mixing variable $\lambda_0$ in $H$ has unbounded support. Indeed arbitrarily many immigrants with jumps larger than a fixed positive number can occur in the preceding unit interval. The mixture cannot have bounded support because the conditional means $xp_v$ are unbounded.
\end{proof}

\subsection{Necessity of complete monotonicity}

\begin{proof}[Proof of necessity in Theorem~\ref{th:jumps}]
Fix $\sigma>r>0$ and let $D_m(q)=\E[A^m\e^{-qA}]$ for $m\in\Nzero$. Differentiate \eqref{eq:pulses} $m$ times in $s$, multiply by $(-1)^m$ and put $s=\sigma-r$. This gives
\begin{equation}\label{eq:evender}
 \E[A^m\e^{-\sigma A-r(C-A)}]
        =\e^{-W_t(r)}D_m(\sigma-r+F_t(r)).
\end{equation}
Every even derivative in $r$ on the left is nonnegative, since it inserts an even power of $C-A$. The two positive Laplace arguments justify differentiation. On compact subintervals of $(0,\sigma)$ we have
\[
 F_t(r)=r-t\Psi(r)+o(t),\qquad W_t(r)=t\Phi(r)+o(t)
\]
with derivatives of any fixed order by smooth dependence of the flow. The term of order zero in $t$ on the right of \eqref{eq:evender} is constant in $r$. Taking $2j$ derivatives, dividing by $t$ and letting $t\downarrow0$ yields
\begin{equation}\label{eq:evenineq}
 D_{m+1}(\sigma)\Psi^{(2j)}(r)-D_m(\sigma)\Phi^{(2j)}(r)\ge0,
 \qquad j\ge1 .
\end{equation}
The pair in Lemma~\ref{lem:pulses} may depend on $t$, but $D_m$ does not.

The ratios $D_{m+1}(\sigma)/D_m(\sigma)$ are nondecreasing by log convexity. A finite upper bound would bound all moments of the exponentially tilted law by a geometric sequence, contrary to its unbounded support. Taking $m\to\infty$ in \eqref{eq:evenineq} gives $\Psi^{(2j)}(r)\ge0$ for every $j\ge1$.

It remains to check the odd derivatives. Put
\[
 m_v(u)=-L_v'(u)/L_v(u),\qquad s_v^2(u)=-m_v'(u).
\]
These are the mean and variance of $J$ under the law weighted by $V\e^{-uJ}$ and normalised. Differentiating \eqref{eq:mechanisms} gives, with $u=B(z)$,
\begin{align}
 \Psi'(z)&=\beta+L'(u)+(\beta u+L(u)-1)m_v(u),\label{eq:psi1}\\
 \Psi''(z)&=L_v(u)\big[(\beta+L'(u))m_v(u)+L''(u)
   -(\beta u+L(u)-1)s_v^2(u)\big].\label{eq:psi2}
\end{align}
As $z\to\infty$, $u\to\infty$ and $\Psi''(z)\to0$. Indeed $L_vm_v=-L_v'\to0$, $L_v s_v^2\le L''$, and $uL''(u)=\E[J(uJ)\e^{-uJ}]\to0$ by domination by $J/\e$. Each odd derivative of order at least three is nondecreasing. If any one were positive somewhere, successive integration on the half-line to its right would contradict the limit of $\Psi''$. Thus all these odd derivatives are nonpositive. This completes the proof.
\end{proof}

\begin{example}\label{ex:two}
Even if all times are retained, a random jump can destroy the Cox representation. Set $V=1$, let $J$ take the values 1 and 100 with equal probabilities and take $\beta=198$. Then $\E J=50.5<\beta$. At $u=\log(10)/99$ the tilted probability of the larger jump is $1/11$, giving $m_v(u)=10$ and $s_v^2(u)=810$. For $V=1$, \eqref{eq:psi2} reduces to
\[
 \Psi''(z)/L(u)=\beta m_v(u)+(1-\beta u)s_v^2(u).
\]
At the indicated point the right-hand side is $1980+810[1-2\log(10)]<0$.
\end{example}

\subsection{Power-law productivity}\label{sec:pareto}

We next prove sufficiency for the continuous Pareto laws that arise in earthquake models. We first need a property of the tilted distribution after the change of variable \eqref{eq:BB}.

\begin{lemma}\label{lem:cm}
Let $V=1$ and let $f$ be nonnegative and nondecreasing on the support of $J$, with at most polynomial growth. The function
\[
 M_f(z)=\frac{\E[f(J)\e^{-B(z)J}]}{L(B(z))}
\]
is completely monotone on $(0,\infty)$.
\end{lemma}

\begin{proof}
Differentiation gives $-M_f'=L(B)\cov_B(J,f(J))$, where the subscript denotes exponential tilting by $B$. Symmetrizing this covariance with two independent copies gives
\begin{equation}\label{eq:sym}
 -M_f'(z)=\int\e^{-yB(z)}M_{f_y}(z)\,F_J(\dd y),
 \qquad f_y(x)=(x-y)_+\big(f(x)-f(y)\big).
\end{equation}
Here $F_J$ is the law of $J$. Each $f_y$ belongs to the same class as $f$, and $\e^{-yB}$ is completely monotone since $B$ is Bernstein. Start with $M_f\ge0$ for every such $f$. If all the required signs hold through order $n$ for every $f$, differentiate \eqref{eq:sym} $n$ times and use the product rule to obtain the sign at order $n+1$. On a compact subinterval of $z>0$ the integrands and their derivatives of any fixed order are bounded by polynomials times decreasing exponentials in the two integration variables. This justifies the induction.
\end{proof}

\begin{proposition}\label{prop:pareto}
Suppose $V=1$ and $J$ has density $C y^{-1-\gamma}$ on $[k,K]$, where $0<k<K\le\infty$, $\gamma>0$ and $\E J<\beta$. Then the process of times is Cox.
\end{proposition}

\begin{proof}
Write $m(u)=-L'(u)/L(u)$. By Lemma~\ref{lem:cm}, $m(B)-k$ is completely monotone. In particular $\E J-m(B)$ is Bernstein. For $D_y(z)=\e^{-yB(z)}/L(B(z))$, integration by parts gives
\begin{equation}\label{eq:intparts}
 Bm(B)=Ck^{-\gamma}D_k-CK^{-\gamma}D_K-\gamma ,
\end{equation}
where the upper endpoint term is omitted when $K=\infty$. Now $D_k'=\e^{-kB}[m(B)-k]$ is completely monotone. For finite $K$,
\[
           -D_K'=D_K\,\E[(K-J)\e^{-BJ}] .
\]
The expectation on the right is completely monotone. Starting from $D_K\ge0$ and differentiating the product inductively shows that $D_K$ is completely monotone as well. Hence \eqref{eq:intparts} has completely monotone derivative. Since $Bm(B)\ge0$, it is Bernstein. Finally \eqref{eq:psi1} gives
\[
 \Psi'=(\beta-\E J)+[\E J-m(B)]+\beta Bm(B).
\]
All terms are Bernstein functions. The result follows from Theorem~\ref{th:jumps}.
\end{proof}

For $K=\infty$ the hypotheses reduce to $\gamma>1$ and $k\gamma/(\gamma-1)<\beta$. No second moment assumption has been made. The finite upper endpoint in Proposition~\ref{prop:pareto} corresponds to conditioning on $J\le K$. Censoring by replacing large jumps by $K$ would put an atom at the endpoint.

\subsection{Deleting small events}

An observation rule which selects large jumps is of particular interest. Even under exponential decay it can change the answer to the representation problem.

\begin{proposition}\label{prop:truncate}
Suppose $0<J\le K<\infty$ and $V=\ind_{\{J\ge d\}}$, with $0<\PP(J\ge d)<1$. Then the process of visible times in \eqref{eq:obs} is not Cox.
\end{proposition}

\begin{proof}
Since $J$ is bounded, $L,L_v$ are real analytic on the real line. The map in \eqref{eq:BB} extends to an increasing analytic bijection of $\R$ onto $(z_-,\infty)$, where
\[
             z_-=-\int_{-\infty}^0\frac{\dd u}{L_v(u)}>-\infty .
\]
Indeed $L_v(u)\ge p_v\e^{-du}$ for $u<0$. Its reciprocal is positive on the real line, so the inverse and $\Psi$ are analytic on $(z_-,\infty)$.

If the process were Cox, the signs of the derivatives of $f=\Psi''$ given by Theorem~\ref{th:jumps} would extend to this whole interval. To see this, expand to the left of any positive argument $z$ within the radius of analyticity,
\[
 (-1)^j f^{(j)}(z-h)=\sum_{n\ge0}
       (-1)^{n+j} f^{(n+j)}(z)\frac{h^n}{n!}\ge0,\qquad h>0 .
\]
All derivatives admit the same local radius. Finitely many such steps suffice on each compact subinterval, by local holomorphic extension and compactness. In particular $\Psi$ would be convex on $(z_-,0]$.

Write $L_h=L-L_v$. As $u=B(z)\to-\infty$, $L_h(u)/L_v(u)\to0$ by dominated convergence after division by $\e^{-du}$. Also $|u|/L_v(u)\to0$. Consequently
\[
       \Psi(z)=1+\frac{\beta u-1+L_h(u)}{L_v(u)}
                  \longrightarrow1\qquad (z\downarrow z_-).
\]
But $\PP(\epsilon\le J<d)>0$ for some $\epsilon>0$. Thus $L_h(u)$ grows at least exponentially in $|u|$ and $\Psi(z)>1$ just to the right of $z_-$. This contradicts convexity with endpoint values 1 and $\Psi(0)=0$.
\end{proof}

The boundedness assumption makes the continuation through zero possible. The following example illustrates how the criterion can also be used for an unbounded law without continuing its Laplace transform.

\begin{example}\label{ex:unbounded}
Let $\PP(J>y)=y^{-5}$ for $y\ge1$, $\beta=1.26$ and $V=\ind_{\{J\ge4\}}$. The complete process of times is Cox by Proposition~\ref{prop:pareto}. Write $M_j=\E J^j$, $b=\beta-M_1$ and let $a,v,c_3$ denote the mean, variance and third central moment of $J$ given $V=1$. At $u=0$ we have $m_v=a$, $m_v'=-v$ and $m_v''=c_3$. Applying $L_v(u)\partial_u$ three times to \eqref{eq:psi1} gives
\[
 \frac{\Psi^{(4)}(0+)}{p_v^3}=
 M_4+2aM_3-(a^2+2v)M_2+b(3c_3+7av+2a^3).
\]
Here $(M_1,M_2,M_3,M_4)=(5/4,5/3,5/2,5)$ and $(a,v,c_3)=(5,5/3,10)$. The right-hand side is $-2491/180$. The visible times therefore fail the criterion of Theorem~\ref{th:jumps}.
\end{example}

\section{Pairs after selection by magnitude}\label{sec:pairproof}

\subsection{The forest seen above a threshold}

We prove Theorem~6.2 and the density formula (6.6) in the article. The density calculation needs only a bounded kernel on the window and a locally integrable prehistory rate. The mixture argument below uses complete monotonicity.

Condition on all points and marks before time zero. On $[0,T)$ put
\[
 b(s)=\mu+\sum_{t_i<0}Y_i g(s-t_i),\qquad (Kf)(s)=\int_s^T g(t-s)f(t)\dd t .
\]
The roots of the forest inside the window are the immigrants and the direct offspring of earlier points. They form a Poisson process with rate $b$. For a single family rooted at $s$, including its root, let $G_f(s)$ denote the expectation of the product of $f$ over all visible family members in the window. For $0\le f\le1$,
\begin{equation}\label{eq:Gsingle}
 G_f(s)=\E[(1-V+Vf(s))\exp\{Y K(G_f-1)(s)\}],\qquad
 \log\mathcal G_f=\int_0^T b(u)(G_f(u)-1)\dd u ,
\end{equation}
where $\mathcal G_f$ is the functional of the forest. Set $q(s)=K(1-G_0)(s)$, which is $Q(T-s)$ in (6.5) for a magnitude threshold. The void interpretation makes $q$ nonincreasing. Write
\[
 \ell(s)=\E[V\e^{-Yq(s)}],\quad m(s)=\frac{\E[VY\e^{-Yq(s)}]}{\ell(s)},\quad
 h_i(s)=\E[(1-V)Y^i\e^{-Yq(s)}]\quad(i=1,2).
\]
Here $h_1\le\E Y$, $h_2$ is bounded by hypothesis and $m$ is positive, bounded and nondecreasing. These statements about $m$ follow by monotone likelihood ratios with respect to the visible birth law and $\E Y<\infty$.

The derivatives $D_i=\partial_z^iG_{zf}|_{z=0}$ for $i=1,2$ give
\[
 D_1=\ell f+h_1 K D_1,\qquad
 D_2=h_1 K D_2+h_2(KD_1)^2+2\ell m f KD_1 .
\]
Equivalently, compare coefficients of the probability generating series of the visible count, with each point weighted by $f$. All terms are nonnegative, so the coefficients can be integrated by monotone convergence. Introduce
\begin{align}
 R(s,t)&=g(t-s)+\int_s^t g(u-s)h_1(u)R(u,t)\dd u,\label{eq:res}\\
 B(s)&=b(s)+\int_0^s B(u)h_1(u)g(s-u)\dd u.\label{eq:source}
\end{align}
Iteration converges on every finite interval by the exponential series bound with rate $g_{\max}\E Y$. Then $KD_1(s)=\int_s^T R(s,t)\ell(t)f(t)\dd t$ and
$\int b(I-h_1K)^{-1}r=\int B r$ for bounded $r$. Here $h_1$ acts by multiplication.

Differentiating the exponential in \eqref{eq:Gsingle} as well, we obtain the symmetric kernel, apart from $\ell(s)\ell(t)$ and a constant independent of $s,t$,
\begin{align}
 A(s,t)={}& B(s)B(t)+
   \int_0^{s\wedge t} B(u)h_2(u)R(u,s)R(u,t)\dd u\notag\\
 &+ B(s\wedge t)m(s\wedge t)R(s\wedge t,s\vee t).\label{eq:symker}
\end{align}
More precisely $\mathcal G_0\ell(s)\ell(t) A(s,t)$ on $s<t$ is the ordered density of those two visible times and no others. Indeed the integral on the square against $f(s)f(t)$ gives the second derivative of $\mathcal G_{zf}$ at zero, and polarisation identifies the symmetric measure. In the first two terms the visible vertices are in separate rooted families or their lineages separate at a hidden vertex. In the last term the earlier visible vertex is an ancestor of the later one.

If one keeps the two magnitudes, repeat the differentiation with $f(s,M)$. For $s<t$ this replaces $m(s)$ in the last term by $Y_1$, and the two factors $\ell$ by the correspondingly weighted magnitude measures. Thus $a_{st}$ and $b_{st}$ in (6.6), conditionally on the prehistory, are respectively the first line of \eqref{eq:symker} and $B(s)R(s,t)$. To integrate out the history, average each coefficient multiplied by $\mathcal G_0$. Positivity of $b_{st}$ for $g(t-s)>0$ follows from $B\ge\mu$ and $R(s,t)\ge g(t-s)$. Finiteness almost everywhere follows from integrability of the pair density, even when the productivity variance is infinite.

\subsection{A representation by nonnegative products}

For the proof of Theorem~6.2, the first line of \eqref{eq:symker} already has the desired form $\int v(s)v(t)\,\nu(\dd v)$ with $v\ge0$. To handle the second, extend $h_1$ by zero before time zero and extend $R(u,t)$ by \eqref{eq:res} for $u<0$. Put
\[
 a=\left(\int_0^\infty g(v)\dd v\right)^{-1}>\E Y,\qquad
 \omega(\dd u)=\mu a\,\dd u+\sum_{t_i<0}Y_i\delta_{t_i}(\dd u).
\]
For $s\ge0$, $\int_{u\le s}g(s-u)\,\omega(\dd u)=b(s)$ almost surely. Iteration of \eqref{eq:res} from the other end gives
\[
 R(u,s)=g(s-u)+\int_u^s R(u,v)h_1(v)g(s-v)\dd v,\qquad
 B(s)=\int_{u\le s} R(u,s)\,\omega(\dd u).
\]
The second identity follows by termwise integration and \eqref{eq:source}.

Suppose first $g(t)=\sum_{i=1}^d c_i\e^{-\beta_i t}$ with $c_i>0$ and $0<\beta_1<\cdots<\beta_d$. Put $k=g(0)$ and denote the Laplace transform by $\widehat g$. Then
\[
 \frac{1}{\widehat g(z)}=a+\frac{z}{k}+
                 \sum_{j=1}^{d-1}\nu_j\frac{z}{z+r_j},\qquad \nu_j>0 .
\]
In fact $\widehat g(z)=\sum_i c_i/(z+\beta_i)$ decreases strictly between consecutive poles, with one simple zero $-r_j$ in each intervening interval. The residues $1/\widehat g'(-r_j)$ of the reciprocal are negative. Partial fractions and evaluation at zero and infinity give the formula.

Consider a continuous-time Markov chain with a central state 0, jumps from 0 to $j$ at rate $k\nu_j$, jumps from $j$ to 0 at rate $r_j$, and killing at 0 at rate $ka$. By conditioning on the first jump, the Laplace transform of its return probability from 0 to 0 is
\[
 \left(z+ka+k\sum_j \nu_j\frac{z}{z+r_j}\right)^{-1}=\widehat g(z)/k .
\]
At calendar time $v$ change the killing rate to $k\{a-h_1(v)\}\ge0$. If $P_{u,t}$ is the resulting transition matrix on the live states, variation of constants in the finite-dimensional transition equations gives
\[
 kP_{u,t}(0,0)=g(t-u)+\int_u^t g(v-u)h_1(v)kP_{v,t}(0,0)\dd v .
\]
Only the diagonal entry at 0 has changed. Hence $kP_{u,t}(0,0)=R(u,t)$. Start the modified chain at 0 at time $u$ and let $Z_u(s)$ be the indicator that it is at 0 at time $s$, set to zero before $u$ and after killing. By the Markov property,
\begin{equation}\label{eq:chainprod}
 B(s\wedge t)R(s\wedge t,s\vee t)=
 k^2\int\omega(\dd u)\,\E[Z_u(s)Z_u(t)] .
\end{equation}
As $m(s\wedge t)$ is a nonnegative mixture of indicator products, this proves the required representation.

Finally any bounded integrable completely monotone $g$ continuous at zero is a mixture of exponentials with a finite mixing measure and no mass at zero \citep{SSV}. Retain rates at most $2^j$ and round them upwards to the nearest multiple of $2^{-j}$. The finite sums $g_j$ increase to $g$. Keep $\omega,h_1,h_2,\ell,m$ fixed and form $R_j$ using $g_j$, $B_j(s)=\int_{u\le s}R_j(u,s)\,\omega(\dd u)$. Discard any initial identically zero sums. The chain argument still applies since $a_j=(\int g_j)^{-1}\ge a$. Termwise monotone convergence gives $R_j\uparrow R$ and $B_j\uparrow B$. The normalised densities converge in total variation. Mixtures of $P\otimes P$ on a compact interval form a weakly closed set by compactness of the space of mixing probabilities and continuity of the product map. Window endpoints have zero mass here.

For strictness let $w$ be the signed cut and $v=\ell w$. Keep the part $m(0)$ of $m$ and the background component $\mu a\,\dd u$ of $\omega$ on $[0,T]$. By Jensen's inequality in \eqref{eq:chainprod}, the quadratic form for the unnormalised kernel is bounded below by
\[
  \mu a m(0)\int_0^T\left(\int_u^T R_j(u,s)v(s)\dd s\right)^2\dd u .
\]
This passes to the limit by dominated convergence. If it vanishes, \eqref{eq:res} implies $Kv=0$ almost everywhere. The exponential mixture gives absolute continuity of $g$ on $[0,T]$ and $\int_0^T |g'|=g(0)-g(T)<g(0)$. Differentiating $Kv=0$ almost everywhere yields $g(0)\|v\|_\infty\le\{g(0)-g(T)\}\|v\|_\infty$. This contradicts $|v|=\ell>0$. Thus the conditional split probability is strictly less than one half.

\section{Stationary simulation and numerical checks}

\subsection{Families entering the observation interval}

Let $H$ be the longest observation horizon, $n=\E Y\int g$ and $\bar\lambda=\mu/(1-n)$. A finite initialisation interval may omit important contributions from earlier roots if offspring delays have a long tail. For an earlier treatment of exact Hawkes simulation see \citet{MR}. Here we sample from the measure of families intersecting $[0,H)$ by distinguishing one observed vertex. The construction does not use a bound on the duration of a cluster.

Let $C$ be a family rooted at zero, with relative times $\tau_v$ for vertices $v$. The required intensity on families of absolute times is obtained by mapping the Poisson intensity $\mu\,\dd u\,\PP_C(\dd C)$ to $u+C$ and keeping nonempty intersections. Enlarge this intensity by a sum over all vertices satisfying $0\le u+\tau_v<H$. Keep a proposed family only if $v$ is its first vertex in that interval. Exactly one vertex meets both conditions in each hitting family, almost surely. By the restriction and mapping properties of Poisson processes this recovers precisely the required family process.

For vertices of generation $j$, the change of variable $s=u+\tau_v$ gives mass $\mu Hn^j$, with $s$ uniform on the interval. Generation zero therefore gives an ordinary Poisson sample of roots with mean $\mu H$. The remaining candidates have Poisson mean $\bar\lambda Hn$. For each of these draw a distinguished generation $j\ge1$ with probability $(1-n)n^{j-1}$. Draw the $j$ lags independently with density $g/\int g$ and determine the ancestor times backwards from $s$. If the immediate parent is in the interval the family is rejected immediately. Otherwise all ancestors precede the interval. The distinguished point has the ordinary magnitude law and each ancestor has the law weighted by $Y/\E Y$.

To see the weighting, an integration over the choice of a particular child of a parent with productivity $Y$ contributes $Yg(t)\dd t$. By the Poisson integration formula the remaining children form an independent Poisson process with the original intensity given $Y$ \citep{Last}. Iterating this identity along the line of descent gives the stated distributions and the factor $n^j$. Generate all remaining branches, including the offspring of the distinguished point, by ordinary reproduction. Reject if a further vertex lies in $[0,s)$. No branch beginning at or beyond $H$ can return. All families are finite almost surely by subcriticality. The computation can be expensive for highly variable productivity, even when it terminates almost surely. In the simulations every magnitude law has bounded support. No burn-in, duration cutoff or substitution of the mean productivity is used.

\subsection{Parameters and implementation}

In the simulations $M-M_0$ has density proportional to $10^{-x}$ on $[0,2]$. Thus $\E Y=(1-10^{-0.4})/(0.2\times0.99)$ under magnitude-dependent reproduction, and the density for ancestor magnitudes is proportional to $10^{-0.2x}$. The normalised Omori delay is $(p-1)(U^{-1/(p-1)}-1)$ for uniform $U$ on $(0,1)$. The stationary sample on $[0,200\,000)$ supplies the two shorter samples by restriction to $[0,10\,000)$ and $[0,50\,000)$. In the recording-loss controls the first waiting time is exponential of rate $0.1$ and subsequent waiting times are the blind time plus an independent exponential of that rate. The output count then has a smaller mean than the input count.

The binomial test uses the upper tail including the observed value. All cuts are specified independently of the records. For the tilted cut we use the normalised distribution with density proportional to
\[
  10^{-x}\exp\left[-10^{0.8x}\frac{n}{\E Y}
                      \int_0^{2-s} f(v)\dd v\right],\qquad 0\le x\le2 .
\]
We integrate the density on 8193 equally spaced points by trapezoidal quadrature and invert the cumulative integral at 0.6. We interpolate the cut linearly between 1025 equally spaced times. In control simulations without magnitude-dependent reproduction, the column labelled tilted uses the same fixed reference curve as for $p=1.3$, $n=0.5$. The curve has no fitted parameters. Numerical approximation of a deterministic boundary does not change the binomial size bound. The additional fixed cut used for comparison at tail probability $0.4$ is $M_0-\log_{10}(0.406)$, since the truncated survival probability at excess $x$ is $(10^{-x}-0.01)/0.99$.

For the matrix test the training interval comprises the first half of each horizon. The score for the homogeneous candidate uses only counts $(2,0),(1,1),(0,2)$, whereas the full candidates use all counts up to order $2\ell+|h|\le5$. An observed count outside the support of a score contributes a factor one. The candidate stakes are $0.01,0.025,0.05,0.1,0.2,0.4,0.6,0.8$. We keep a candidate only if its training log product exceeds zero, otherwise taking a constant factor of one. No subsequent selection is performed on the evaluation half. Table~\ref{tab:all} gives the four main rejection frequencies. The largest absolute deviation of the sample mean count from the theoretical mean divided by its estimated Monte Carlo standard error was 1.64 across the 69 settings without recording losses, counting the three horizons separately.

\begin{table}[!htbp]
\centering\footnotesize
\caption{Rejection frequencies for all settings. Within each group the three columns refer to 1000, 5000 and 20\,000 expected input events. Each entry is based on 1000 replicates. The first two tests use times only. The last two use magnitudes, with a fixed or a time-dependent boundary. Marked rows use magnitude-dependent productivity. Other rows have independent magnitudes.}\label{tab:all}
\medskip
\renewcommand{\arraystretch}{1.13}\setlength{\tabcolsep}{3.35pt}
\begin{tabular}{lr*{12}{r}}\hline
 & &\multicolumn{3}{c}{Halves}&\multicolumn{3}{c}{Polynomial}&\multicolumn{3}{c}{Fixed cut}&\multicolumn{3}{c}{Tilted cut}\\
\cline{3-5}\cline{6-8}\cline{9-11}\cline{12-14}
Law&$n$&1&5&20&1&5&20&1&5&20&1&5&20\\\hline
Poisson & $\cdot$ & .039 & .043 & .048 & .000 & .005 & .002 & .046 & .036 & .046 & .027 & .023 & .010\\
Gamma Cox & $\cdot$ & .032 & .045 & .038 & .000 & .000 & .004 & .042 & .045 & .048 & .029 & .021 & .009\\
Exponential & 0.25 & .000 & .000 & .000 & .000 & .000 & .001 & .041 & .042 & .049 & .026 & .020 & .008\\
Exponential & 0.50 & .000 & .000 & .000 & .000 & .002 & .000 & .034 & .045 & .043 & .024 & .026 & .006\\
Exponential & 0.75 & .000 & .000 & .000 & .000 & .000 & .001 & .045 & .045 & .051 & .033 & .021 & .013\\
Omori, $p=1.3$ & 0.25 & .000 & .000 & .000 & .000 & .000 & .000 & .037 & .042 & .048 & .026 & .017 & .010\\
Omori, $p=1.3$ & 0.50 & .000 & .000 & .000 & .000 & .000 & .000 & .036 & .027 & .065 & .025 & .022 & .011\\
Omori, $p=1.3$ & 0.75 & .000 & .000 & .000 & .000 & .001 & .000 & .038 & .047 & .052 & .032 & .017 & .010\\
Omori, $p=2$ & 0.25 & .000 & .000 & .000 & .001 & .000 & .000 & .053 & .043 & .041 & .047 & .026 & .006\\
Omori, $p=2$ & 0.50 & .000 & .000 & .000 & .000 & .001 & .000 & .042 & .044 & .054 & .025 & .021 & .007\\
Omori, $p=2$ & 0.75 & .000 & .000 & .000 & .002 & .000 & .001 & .031 & .045 & .035 & .028 & .019 & .011\\
Delayed & 0.25 & 1.000 & 1.000 & 1.000 & .913 & 1.000 & 1.000 & .031 & .046 & .048 & .032 & .015 & .011\\
Delayed & 0.50 & 1.000 & 1.000 & 1.000 & .988 & 1.000 & 1.000 & .034 & .050 & .036 & .020 & .014 & .008\\
Delayed & 0.75 & 1.000 & 1.000 & 1.000 & .962 & 1.000 & 1.000 & .040 & .046 & .049 & .031 & .022 & .016\\
Marked exp. & 0.25 & .000 & .000 & .000 & .000 & .000 & .001 & .066 & .091 & .138 & .071 & .133 & .266\\
Marked exp. & 0.50 & .000 & .000 & .000 & .000 & .000 & .000 & .066 & .095 & .215 & .075 & .142 & .362\\
Marked exp. & 0.75 & .001 & .000 & .000 & .000 & .000 & .000 & .043 & .087 & .119 & .059 & .110 & .235\\
Marked, $p=1.3$ & 0.25 & .000 & .000 & .000 & .000 & .000 & .001 & .056 & .061 & .084 & .058 & .083 & .127\\
Marked, $p=1.3$ & 0.50 & .000 & .000 & .000 & .001 & .000 & .000 & .056 & .087 & .172 & .073 & .117 & .290\\
Marked, $p=1.3$ & 0.75 & .000 & .000 & .000 & .000 & .000 & .000 & .058 & .109 & .204 & .067 & .130 & .293\\
Marked, $p=2$ & 0.25 & .000 & .000 & .000 & .000 & .000 & .002 & .058 & .076 & .096 & .059 & .094 & .181\\
Marked, $p=2$ & 0.50 & .000 & .000 & .000 & .000 & .001 & .000 & .053 & .080 & .176 & .069 & .112 & .305\\
Marked, $p=2$ & 0.75 & .000 & .000 & .000 & .000 & .002 & .000 & .053 & .093 & .144 & .063 & .109 & .238\\
Blind time 0.10 & $\cdot$ & .169 & .629 & .989 & .013 & .080 & .534 & .043 & .045 & .054 & .035 & .022 & .020\\
Blind time 0.25 & $\cdot$ & .652 & 1.000 & 1.000 & .118 & .664 & .976 & .035 & .046 & .046 & .031 & .023 & .013\\
\hline\end{tabular}
\end{table}

\subsection{Catalogue extraction and clock origins}

We downloaded annual event lists from the Southern California Earthquake Data Center with event type \texttt{eq} and selected geographic type \texttt{l}. The archived query responses are dated 23 November 2026. All 45 annual responses were below the limit of 20\,000 events per request. Filtering by geographic type retained 115\,914 of 122\,031 records, with no duplicate event identifiers. The one pair with equal reported times has magnitudes 2.56 and 2.67 and distinct identifiers. Both records were retained. No random jitter, declustering or interpolation of missed events was used. The observation span corresponds to 16\,435 days of 86\,400 seconds each. Origin times are assigned to half-open windows and a point exactly at a midpoint belongs to the second half.

For the sensitivity analysis we shifted a window of width $w$ by $jw/16$ for $j=0,\ldots,15$ and retained complete windows only. For each cut $M_d$ we averaged $(2q)^D(2-2q)^{B-D}$ over these origins, all 16 widths and $q$ in $\{0.51,0.525,0.55,0.60,0.65,0.70,0.80,0.90\}$. This is an arithmetic mean of products. Multiplying products from overlapping windows would invalidate the argument. For a fixed collection the expectation bound follows by linearity. The respective averages at thresholds 2, 2.5, 3 and 3.5 were $8935.97$, $50.79$, $3.26$ and $1.73$. The first value is strongly affected by 32-second windows and data below magnitude 2.5, where completeness is of particular concern. We use this calculation to assess sensitivity, not as an independent test of the results of the initial scan.

The fixed threshold in the theoretical model acts at birth and removes each event according to its own mark. Loss of events during high activity changes the observation rule. The comparison with a filtered Poisson process in the article addresses this difference. It does not estimate a detection function for the Southern California network.

\end{document}